\documentclass[11pt,reqno]{amsart}
\usepackage[T1]{fontenc}
\usepackage{lmodern}
\usepackage{amsmath,amssymb,amsthm}
\usepackage{graphicx}
\usepackage[expansion=false]{microtype}
\newtheorem{theorem}{Theorem}[section]
\newtheorem{lemma}[theorem]{Lemma}
\newtheorem{proposition}[theorem]{Proposition}
\newtheorem{corollary}[theorem]{Corollary}
\theoremstyle{remark}

\theoremstyle{definition}
\newtheorem{definition}[theorem]{Definition}

\makeatletter
\renewcommand{\@settitle}{%
  \begin{center}
    \bfseries\resizebox{\linewidth}{!}{\@title}%
  \end{center}%
}
\makeatother
\title[The integral Lawson cycle map for one-cycles]%
{The integral Lawson cycle map for one-cycles on rational connected varieties}
\author{Wenchuan Hu}
\author{Peihan Wu}
\address{School of Mathematics, Sichuan University, Chengdu 610064, P. R. China}
\email[Wenchuan Hu]{wenchuan@scu.edu.cn, huwenchuan@gmail.com}
\email[Peihan Wu]{3119567113@qq.com}

\date{14 December 2026}
\subjclass[2020]{Primary 14C25, 14C30; Secondary 14F45, 14M22}
\keywords{Lawson homology, integral generalized Hodge conjecture,
rational connectedness, families of nodal curves}
\begin{document}

\begin{abstract}
For smooth projective complex varieties separably rationally connected
in codimension one, the Lawson cycle map for one-cycles is known
to be an isomorphism over \(\mathbb{Q}\). We prove that it is an
isomorphism over \(\mathbb{Z}\) in every degree \(k\geq2\).
We lift Lawson classes to families of holomorphic maps from nodal
curves and deform topological fillings relative to their prescribed
boundaries. The comparison implies the integral generalized Hodge
conjecture for one-cycles.
\end{abstract}

\maketitle
\tableofcontents

\section{Introduction}

Let \(X\) be a connected smooth projective complex variety of
dimension \(d\). For \(0\leq p\leq d\), let \(\mathcal{Z}_p(X)\)
denote the group of algebraic \(p\)-cycles with the Lawson topology.
Lawson \cite[ Theorem~3]{LawsonCycles} proved
that complex suspension induces a homotopy equivalence
\(\mathcal{Z}_p(X)\simeq\mathcal{Z}_{p+1}(\Sigma X)\), where
\(\Sigma X\) is the projective cone over \(X\). In his paper,
Friedlander \cite[Definition~2.3 and Proposition~2.4]{FriedlanderLawson}
defined Lawson homology via the homotopy-theoretic group completion
of the Chow monoid of effective \(p\)-cycles and identified \(L_pH_{2p}(X)\)
with the group of \(p\)-cycles modulo algebraic equivalence.

We study the case \(p=1\). Integration of cycles followed by
Almgren's isomorphism \cite{Almgren} gives the cycle map
\cite[Theorem~4.3]{LimaFilhoCycleMap}
\[
 \Phi_{1,k}^{X}\colon
 L_1H_k(X)=\pi_{k-2}(\mathcal{Z}_1(X),0)
 \longrightarrow H_k(X,\mathbb{Z}),\qquad k\geq2 .
\]
Unless otherwise indicated, we use singular homology and cohomology
of the analytic space with integral coefficients.

We omit the superscript \(X\) when the variety is clear and write
\[
 K_{1,k}(X)=\ker\Phi_{1,k}^{X},\qquad
 C_{1,k}(X)=\operatorname{coker}\Phi_{1,k}^{X}.
\]

\subsection{Integral comparison and support}
We use the notion of separable rational connectedness in
codimension one from \cite[Definition~1.8 and \S2.1]{TianLocalGlobal}.
Over \(\mathbb{C}\) this means that
there is a morphism \(f\colon\mathbb{P}^1\longrightarrow X\) with
\[
 f^*T_X\simeq\bigoplus_{i=1}^{d}\mathcal{O}_{\mathbb{P}^1}(a_i),
 \qquad a_i\geq0,\qquad \#\{i:a_i=0\}\leq1 .
\]
Here \(T_X\) denotes the tangent bundle. A smooth projective
rationally connected variety of positive dimension admits a very
free curve, for which all the \(a_i\) are positive.

If \(X\) is separably rationally connected in codimension one,
\(\Phi_{1,k}^{X}\otimes\mathbb{Q}\) is already known to be an
isomorphism for every \(k\geq2\). More precisely, Tian observed
\cite[\S8.1, p.~776]{TianLocalGlobal} that a positive integer
annihilates both \(K_{1,k}(X)\) and \(C_{1,k}(X)\).
This follows from the decomposition of the diagonal
\cite[Corollary~2.6]{TianLocalGlobal} and Voineagu's results on
the action of correspondences
\cite[Proposition~4.1 and Remark~4.1]{VoineaguComparison}.
The integral problem is to show that both torsion groups vanish.
Our main theorem proves this conjecture of Tian
\cite[Conjecture~8.2]{TianLocalGlobal}.

\begin{theorem}\label{thm:main}
Let \(X\) be a smooth projective complex variety that is separably
rationally connected in codimension one. Then for every \(k\geq2\)
the integral cycle map is an isomorphism
\[
 \Phi_{1,k}^{X}\colon L_1H_k(X)\xrightarrow{\ \simeq\ }H_k(X,\mathbb{Z}).
\]
In particular this holds for every smooth projective rationally
connected complex variety.
\end{theorem}

The lower bound \(k=2\) corresponds to \(\pi_0\) in the definition
of Lawson homology. Only \(k\leq 2d\) need be considered for support,
since \(X^{\mathrm{an}}\) has real dimension \(2d\).

For \(2\leq k\leq 2d\), write \(T_1H_k(X,\mathbb{Z})=\operatorname{im}\Phi_{1,k}^X\)
and define
\[
 G_1H_k(X,\mathbb{Z})=
 \sum_{\dim Z\leq k-1}
 \operatorname{im}\bigl(H_k(Z,\mathbb{Z})\longrightarrow H_k(X,\mathbb{Z})\bigr).
\]
Here \(Z\) runs through closed reduced algebraic subsets, possibly
singular. We take the sum of the images without saturation.

Grothendieck's counterexample \cite[\S\S1--2]{GrothendieckHodge}
shows that the original formulation of the generalized Hodge
conjecture fails even with rational coefficients.
Following his reformulation, we take the largest
rational Hodge substructure of \(H_k(X,\mathbb{Q})\) of types
\((-a,-b)\) with \(a,b\geq1\). Denote its inverse image under
\(H_k(X,\mathbb{Z})\to H_k(X,\mathbb{Q})\) by
\(\widetilde{F}_1H_k(X,\mathbb{Z})\). This group contains all
torsion. The integral generalized Hodge conjecture for one-cycles
asserts \(G_1H_k=\widetilde{F}_1H_k\).

\begin{corollary}\label{cor:support}
Under the hypotheses of Theorem~\ref{thm:main}, for \(2\leq k\leq2d\)
one has
\[
 G_1H_k(X,\mathbb{Z})=\widetilde{F}_1H_k(X,\mathbb{Z})=H_k(X,\mathbb{Z}).
\]
One closed algebraic subset of dimension at most \(k-1\) supports
all integral classes in a fixed degree \(k\).
\end{corollary}

\begin{proof}
Walker \cite[Proposition~2.8]{WalkerMorphicAJ} gives the integral
inclusion \(T_1H_k\subseteq G_1H_k\). By Theorem~\ref{thm:main}
the left side is all of \(H_k(X,\mathbb{Z})\).
For any support \(Z\) in the definition of \(G_1\), the Hodge
indices of \(H^k(Z,\mathbb{Q})\) are at most \(\dim Z<k\)
by \cite[Theorem~8.2.4(ii)]{DeligneHodgeIII}. By duality and
strictness for morphisms of mixed Hodge structures, the image of
\(H_k(Z,\mathbb{Q})\) in the pure structure \(H_k(X,\mathbb{Q})\)
has types \((-a,-b)\) with \(a+b=k\) and \(a,b\leq k-1\)
\cite[Proposition~8.2.2]{DeligneHodgeIII}.
Thus \(a,b\geq1\). Passing to the integral inverse image gives
\(G_1H_k\subseteq\widetilde{F}_1H_k\), including torsion.
Finally take the union of supports for a finite set of generators.
\end{proof}

In degree two this is the integral Hodge assertion for one-cycles.
In degree three the support has dimension at most two. If \(k>d\),
one may take \(Z=X\) since \(d\leq k-1\).

For rationally connected \(X\), we proved in
\cite[Theorem~3.2]{HuWuHodge} that \(\Phi_{1,2}^{X}\) is an
isomorphism, that \(\Phi_{1,3}^{X}\) and \(\Phi_{1,4}^{X}\) are
surjective, and that every spherical homology class lies in the
Lawson image.

For \(k\geq\max\{2,d\}\), the integral isomorphism already follows
from the rational comparison and the bound on the exponent of the
kernel recalled above. Assume \(d\geq3\). Under Friedlander--Lawson
duality \cite[Theorem~2.3]{VoineaguComparison}
the weight is \(q=d-1\) and the cohomological degree is \(2d-k\leq q+1\).
By \cite[Corollary~3.1(a) and (b)]{VoineaguComparison}, the bound
on the kernel gives injectivity and rational surjectivity implies
integral surjectivity.
The norm residue isomorphism theorem \cite{VoevodskyNormResidue}
supplies the Bloch--Kato hypothesis. In smaller dimensions one
uses the curve and divisor comparison formulas.
Thus the surjectivity problem left by these results in the
rationally connected case concerns \(5\leq k<d\), a range that
first occurs in dimension six.

The first version of this paper established surjectivity for
rationally connected smooth complete intersections of ample
divisors in rational homogeneous spaces. The proof lifted Schubert
classes below the middle dimension and used the stable comparison
in the remaining degrees. In this revision we treat arbitrary
Lawson classes and prove injectivity as well. The additional step is to deform a
topological filling while keeping its prescribed holomorphic
boundary fixed.

\subsection{Outline of the proof}
For a smooth projective complex variety \(Y\),
Section~\ref{sec:families} defines a complex \(E_\bullet(Y)\)
of families of maps of curves over ordered simplices, and a
subcomplex \(E_\bullet^{\mathrm{hol}}(Y)\) of maps holomorphic on
the fibres. Finite covers on faces are counted with their degrees.
For \(r=k-2\) the comparison is governed by the commutative square
\[
\begin{array}{ccc}
 H_r(E_\bullet^{\mathrm{hol}}(Y))&
       \xrightarrow{\ j_*\ }&L_1H_k(Y)\\
 {\scriptstyle i_*}\downarrow &&\downarrow{\scriptstyle\Phi_{1,k}^Y}\\
 H_r(E_\bullet(Y))&\xrightarrow{\ t_*\ }&H_k(Y,\mathbb{Z}).
\end{array}
\]
Here \(i\) is the inclusion, \(j\) takes the image cycle with
multiplicities, and \(t\) is the topological trace.

Theorem~\ref{thm:lift} gives the surjectivity of \(j_*\) with
integral coefficients. For rationally connected \(Y\),
Theorem~\ref{thm:replacement} and Corollary~\ref{cor:relative}
identify \(i_*\) by deforming families relative to the boundary of
a filling. The simultaneous construction in
Proposition~\ref{prop:sim} uses the right inverse at the nodes
and the area estimate of Lemmas~\ref{lem:node-inverse}
and~\ref{lem:packing}. Theorem~\ref{thm:trace} computes \(t_*\)
by excision and a calculation on spheres.
Section~\ref{sec:conclusion} proves Theorem~\ref{thm:main}, using
the integral correspondences of Proposition~\ref{prop:retract}
to pass from rational connectedness to the stated generality.

Section~\ref{sec:surface-traces} concerns the choice of representatives.
For rationally connected targets we construct continuous families of
signed algebraic cycles from surface bundles of arbitrary genus.
In the case of sphere bundles the cycles are supported on rational
curves. This gives such representatives for lifted Schubert classes
below the middle dimension and for spherical classes in degree five.

\section{Reduction to rationally connected varieties}
We recall the action of correspondences used in the reduction.
Write \(\operatorname{CH}_i\) for the group of dimension-\(i\)
cycles modulo rational equivalence. A degree-zero correspondence
from \(M\) to \(N\) is a class in
\(\operatorname{CH}_{\dim M}(M\times N)\) for smooth projective
varieties \(M,N\). Its action on Lawson homology is compatible
with composition by \cite[Definition~4.1(1) and Proposition~4.2]{HuLi}.
For compatibility with the comparison map it suffices to use the
case of a self-correspondence
\cite[\S4, diagram~(5), p.~1969]{VoineaguComparison}. Indeed let
\(T=M\times N\), with projections \(p,q\) and sections \(i,j\)
of \(p,q\), respectively, obtained using fixed complex points.
Since \(p\circ i=\operatorname{id}_M\) and
\(q\circ j=\operatorname{id}_N\), identifying morphisms with
their graphs gives
\[
 \Gamma=q\circ(j\circ\Gamma\circ p)\circ i
\]
for a correspondence \(\Gamma\) from \(M\) to \(N\).
The middle factor is a self-correspondence of \(T\). The two outer
maps act by proper pushforward, which commutes with comparison.
We may therefore use degree-zero correspondences between
varieties of different dimensions on both comparison groups.

\begin{proposition}\label{prop:retract}
Let \(X\) satisfy the geometric hypothesis of
Theorem~\ref{thm:main}, with \(d\geq2\). There are a smooth
projective rationally connected complex variety \(W\) and integral
Chow correspondences of degree zero
\[
 A\in\operatorname{CH}_d(X\times W),\qquad
 B\in\operatorname{CH}_{\dim W}(W\times X)
\]
such that \(B_* A_*\) acts as the identity on both \(K_{1,k}(X)\)
and \(C_{1,k}(X)\) for every \(k\geq2\).
\end{proposition}

\begin{proof}
If \(X\) is rationally connected, take the diagonal. Otherwise
\cite[Definition~2.1 and Lemma~2.2]{TianLocalGlobal} gives a normal
proper model over a smooth projective curve \(C_0\) whose geometric
generic fibre contains a very free curve in its smooth locus.
We are in characteristic zero. Take the Stein factorization through
a normal, hence smooth, curve \(C\) \cite[Tag~03H0]{Stacks}.
The finite map to \(C_0\) is generically \'etale. Over an algebraic
closure of the original function field the geometric generic fibre
splits according to the embeddings of \(\mathbb{C}(C)\).
The new geometric generic fibre is connected by Stein factorization
and normal since the ground field is perfect. It is integral.
The conjugate components are permuted transitively, so the very
free curve yields one on the new geometric generic fibre.

First take a proper resolution that is an isomorphism over
the smooth locus. The very free curve lifts to its geometric
generic fibre. Choose a smooth projective birational model
\(f\colon Y\longrightarrow C\) of this resolution over \(C\).
By resolving the graph of \(Y\dashrightarrow X\) we may also
assume that \(Y\) has a birational morphism \(\rho\colon Y\to X\).
The geometric generic fibres of the two models are smooth, proper
and birational. Birational invariance of rational connectedness
and openness in smooth proper families give smooth rationally
connected general fibres of \(f\).
By \cite[Theorem~1.1]{GraberHarrisStarr} there is a section
\(\sigma\colon C\longrightarrow Y\).

Take a finite map \(g\colon C\longrightarrow\mathbb{P}^1\) of
degree \(e\). Choose a nonempty open \(U\subset\mathbb{P}^1\)
over which \(g\) is \'etale and \(f\) has smooth rationally
connected fibres. Write \(C_U=g^{-1}(U)\), \(Y_U=f^{-1}(C_U)\) and
\[
 W_U=\operatorname{Res}_{C_U/U}(Y_U).
\]
After a finite \'etale splitting cover of \(U\) this is the product
of the \(e\) families. The exterior tensor product of the
pullbacks of a relatively very ample line bundle on \(Y_U\)
descends by permutation of the factors. Thus \(W_U\) is smooth and
projective over \(U\), with geometrically integral fibres. Take a
smooth projective compactification \(W\) over \(\mathbb{P}^1\),
unchanged over \(U\). Its dimension is \(1+e(d-1)\). Its general
fibre is a product of rationally connected varieties, so \(W\)
is rationally connected by
\cite[Corollary~1.3]{GraberHarrisStarr}.

For \(c\in C_U\) and \(y\in Y_c\), consider the point of
\(W_{g(c)}\) with \(c\)-coordinate \(y\) and \(c'\)-coordinate
\(\sigma(c')\) for each \(c'\ne c\) above \(g(c)\).
This construction is invariant under relabelling the sheets
and defines a morphism \(Y_U\to W_U\). Denote the closure of
its graph by \(A_Y\).\footnote{Over \(U\) we follow the Weil restriction
construction of Z.~Tian and Z.~Xu (arXiv:2612.03876v1, \S8.2, proof
of Proposition~8.3, formula~(8.2)). Localization allows us to use any
smooth projective compactification over \(\mathbb{P}^1\) extending \(W_U\).}
Use the incidence
\[
 W_U\xleftarrow{\ \pi\ }W_U\times_U C_U
       \xrightarrow{\ \operatorname{ev}\ }Y_U
\]
for the reverse correspondence \(B_Y\), taking the closure of
its image cycle in \(W\times Y\). The incidence embeds in
\(W_U\times Y\), since the second coordinate recovers \(c\) by
\(f\), and \(\pi\) is finite \'etale of degree \(e\).

Over \(Y_U\) the intersection defining the composite is the
base change \(Y_U\times_U C_U\) of \(\pi\) along the morphism
\(Y_U\to W_U\). Since \(\pi\) is finite \'etale, the base change
is Tor-independent and each sheet has multiplicity one.
The section \(c=f(y)\) is open and closed. It maps isomorphically
to the diagonal, with multiplicity one, and on its complement
the second coordinate lies in \(\sigma(C_U)\). Taking closures
and applying localization for Chow groups gives
\[
 B_Y\circ A_Y=[\Delta_Y]+R+S
        \quad\text{in }\operatorname{CH}_d(Y\times Y),
\]
where \(R\) is supported on \(Y\times\sigma(C)\) and \(S\) on
\((Y\setminus Y_U)\times Y\). Both act trivially on the kernel
and cokernel by \cite[Proposition~4.1 and Remark~4.1]{VoineaguComparison} in
cycle dimension one. In particular no division by \(e\) occurs.

Let \(\Gamma_\rho\) be the graph of \(\rho\). Set
\(A=A_Y\circ{}^t\Gamma_\rho\) and \(B=\Gamma_\rho\circ B_Y\),
where the superscript \(t\) denotes transposition. Since
\[
 \Gamma_\rho\circ{}^t\Gamma_\rho
       =(\rho,\rho)_*[Y]=[\Delta_X],
\]
the composite acts as the identity on the kernel and cokernel
for \(X\).
\end{proof}

\section{A complex of families of curves}\label{sec:families}

The parameter spaces are real
polyhedra. Complex structures and holomorphic maps always refer to
the curve variable. A finite cover on a parameter face counts with
its degree. The chain groups are integral even when a family has
automorphisms.

\subsection{Curves over an ordered simplex}
Let \(M\) be a smooth manifold. A family over the closed ordered
simplex \(\Delta^r\) consists of a proper map \(C\longrightarrow\Delta^r\) with
compact nodal complex curves as fibres, together with a continuous
map \(s\colon C\longrightarrow M\), called the label. Total spaces are metrizable.
We use the following local models.
\begin{enumerate}
\item On the relative interior of each face the dual graph is
constant, the normalized components are smooth surface bundles and
the two preimages of each node are distinguished locally. On the
interior of the whole simplex the curve is smooth and connected.
\item Near a node there are coordinates \(u,v\) in disks, in which
\(uv=\tau(b)\), with \(b\) a parameter and \(\tau\) continuous.
Outside disjoint such charts we have smooth trivializations of the
bordered surfaces, with complex structures and holomorphic collars
continuous in every vertical derivative. On the regular part we use
continuing holomorphic coordinate disks.
\item On compact subsets of the regular locus, \(s\) is smooth along
fibres, continuously in all vertical derivatives. With respect to a
smooth metric on \(M\) the parametrized area, counted with
multiplicity, of the portion \(|u|,|v|<\epsilon\) tends uniformly to
zero as \(\epsilon\longrightarrow0\) in each sufficiently small plumbing chart.
The condition is independent of the metric by compactness.
\end{enumerate}
Over each closed face we separate the nodes that persist on its
relative interior. We require the resulting families to satisfy
the same local conditions. A persistent node continues
to the boundary because disjoint plumbing charts at a limit contain
all nearby nodes, with at most one node per chart, and an open face
near a boundary point is connected. The two branches continue
separately. After this separation, smoothing any of the remaining
nodes preserves connectedness of each piece. The pieces are indexed
by a finite covering of the face, trivial because the face is
contractible. The closed family of one such piece will be called
the specialization of a normalized component.

\subsection{Prescriptions on faces}\label{subsec:incidence}
The group \(E_r(M)\) is freely generated by the families above
equipped with recursively specified face maps. For \(r=0\) a
generator is a compact connected Riemann surface with its label.
On each proper face, every normalized component over the relative
interior is subject to one of the following two prescriptions.
\begin{enumerate}
\item Discard the component. This is allowed only if its label is
constant on each fibre. Its whole specialization must be discarded
at every smaller face.
\item Retain the component and specify a finite holomorphic map of
degree \(e>0\) to the smooth family of a specified generator on
that face. The source label is the pullback of the target label.
This choice is permitted also for a constant label. The map is
continuous in the parameter and in all derivatives on regular
coordinate disks.
\end{enumerate}
The restriction to a face is the sum of the retained generators
weighted by the degrees of the corresponding maps. We impose the
following compatibility on every closed face, including those
of codimension greater than one.

Each retained map extends as a continuous fibrewise holomorphic
map from the whole specialization over the closed face to the
entire lower family. It has a single value at each node. A
nonconstant branch lifts to the normalization of a target component.
On each stratum the assignments of components, the degrees and the
branches of persistent nodes are fixed. A branch may contract to a
moving point. The sum of the degrees over each target component,
including one whose label is constant, is \(e\).

For each flag of faces, successive restriction must agree with
direct restriction as an equality in the free abelian group.
More precisely, a branch is retained along the flag if and only
if it is retained directly. In this case the two maps to the
same generator agree, including their closed specializations after
separating the intervening persistent nodes. A contraction in a
flag contributes no sheets. Two contractions of a discarded branch
can have different images in a lower family. All such images are
marked below. Constancy of the pulled-back labels then persists
under deformations fixing the marked values.

The degree rule is local on regular disks. A small disk missing the
exceptional values has \(e\) inverse disks. For two successive
degrees \(e,f\), the \(f\) disks in the intermediate family have
\(e\) inverse disks each. The \(ef\) assignments must be those of
the direct prescription. We require this for all flags, continuously
up to smaller faces on slightly smaller disks with all vertical
derivatives. Indeed, once a closed map is given, near a regular value
avoiding nodal and contracted images each preimage persists by the
argument principle. Compactness excludes any further preimages
and the Cauchy estimates give convergence of derivatives. This also
proves the degree count on a special fibre by comparison with a
nearby smooth fibre. To lift a branch through a persistent target
node, use a small connected source neighbourhood over a parameter
star. Over the dense stratum the lifted map takes values in just
one of the two separated coordinate disks, determined by points
mapping off the node. It extends into that disk by continuity of
the original map. Equality of two such lifts on the dense stratum
therefore suffices.

\subsection{Marks on finite diagrams}\label{subsec:marks}
A finite diagram is a finite collection of generators closed
under the face prescriptions, with all the specified incidence
maps. An index distinguishes copies of a geometric model and is
independent of the ambient manifold. Equality of generators includes
the index, the label and the incidence maps on all successive faces.
Only equal generators cancel. An isomorphism
of families respecting the prescriptions gives a prism with
that isomorphism as an end incidence.
Gluing the parameter simplices by the ordered face identifications
gives a finite polyhedron after subdivision. Indeed an identification
around a face fixes its ordered vertices. After one barycentric
subdivision the vertices in a simplex have distinct original face
dimensions, and a second gives an ordinary simplicial complex.

For a finite diagram choose marks on the normalized curves, starting
with both points over every node. In decreasing parameter dimension
mark on the target of each closed incidence the images of all
source marks, the critical values of nonconstant normalized
branches and the images of contracted components. Take the
union over repeated occurrences. Each maximal connected union of contracted components
meets a noncontracted component by connectedness and positive
total degree. Its common value is therefore the image of an
attaching point. Mark both preimages of a persistent node.
Propagate each additional
occurrence, with multiplicity, along the lift of its nonconstant
normalized branch. If it reaches a node, keep that occurrence on
the indicated branch. The other branch already has its original
mark. Use the attaching points for contracted subcurves.
The choice of auxiliary marks does not affect the generators.
There is no requirement to lift arbitrary marks to the source.

On each open stratum the marks form finitely many continuous
multisets. For critical values use the argument principle
on small disks about the zeros of the derivative, and
Riemann--Hurwitz to bound their total multiplicity. Their support
in the nodal total space is closed. Indeed a smooth point outside
it admits a disk all of whose inverse disks avoid the
source marks and the nodes. Shrinking the disks and using properness
excludes other critical or contracted values nearby. Induction
down the faces proves the assertion, allowing multiplicities to
change between strata. Additional closed families of finite marks
of this form may be included at any stage.

\subsection{Chains and prisms}
Denote restriction to the face opposite the \(i\)-th vertex by
\(\partial_i\). Compatibility along flags gives
\(\partial_i\partial_j=\partial_{j-1}\partial_i\) for \(i<j\), so
\(\partial=\sum_i(-1)^i\partial_i\) is a differential.
Smooth postcomposition changes the labels throughout the diagram
and preserves all indices and incidence maps.
To subdivide,
pull back the family on every small simplex with interior in the
original interior. On its faces use the prescribed lower generators
when the stratum changes, and identities within a stratum.
Triangulating \([0,1]\times\Delta^r\) with time first gives the
prism formula for homotopies. With prescribed end triangulations
one extends a triangulation inductively by coning the boundary of
each prism from an interior point. Thus compatible subdivision is
chain homotopic to the identity, also for holomorphic labels.
For constant postcomposition one may discard everything at the
upper end of the prism, with the same rule on all upper edges of
lateral faces. This contracts the induced map to zero.

\subsection{Realizations}
For a topological abelian group \(G\) use the unnormalized complex of
its singular simplicial abelian group. In degree \(r\) this is the
group of continuous maps \(\Delta^r\longrightarrow G\) with pointwise addition.
Normalization preserves homology \cite[Lemma~14.23.9]{Stacks}. In the
Moore complex cycles have all faces zero and boundaries are
fillings with the other faces zero. The resulting homology is
\(\pi_r(G,0)\), with path components in degree zero.

For a compact smooth domain \(D\subset M\), let
\(\mathcal{Z}^{\mathrm{flat}}_2(D)\) be the group of integral
two-cycles with the flat norm
\[
  \mathcal{F}_D(T)=\inf_{T=R+\partial S}
       \bigl(\mathbf{M}(R)+\mathbf{M}(S)\bigr).
\]
Here \(\mathbf{M}\) denotes mass and the integral currents \(R,S\)
are supported in \(D\). Use the complex
\(T_\bullet(M)=\varinjlim_D\operatorname{Sing}_\bullet
\mathcal{Z}^{\mathrm{flat}}_2(D)\), with pointwise addition as above.
For compact \(M\) take \(D=M\). Pushing forward the oriented currents
of all normalized components and adding them gives a chain map
\[
 t\colon E_\bullet(M)\longrightarrow T_\bullet(M).
\]
We justify this pushforward at the nodes, where the label need
only be continuous. On the normalization minus the preimages of
the nodes, integrate pullbacks of compactly supported smooth
two-forms. The area hypothesis gives finite mass. Exhaustion by
compact subsurfaces and the area formula give an integer rectifiable
current \(T\). By Stokes' theorem its boundary is supported on the
finite set \(F\) of node images.

Let \(\omega\) be a compactly supported smooth one-form. Subtract
the differential of a compactly supported function with prescribed
first derivatives at the points of \(F\), so that \(\omega\) vanishes
there. This does not change \(T(d\omega)\). Take a cutoff
\(\chi_\epsilon\) equal to zero on the balls of radius \(\epsilon\)
about \(F\) and to one outside the balls of radius \(2\epsilon\),
with \(|d\chi_\epsilon|\leq C/\epsilon\). Then
\(T(d(\chi_\epsilon\omega))=0\). On the intervening annuli
\(|\omega|=O(\epsilon)\), so the difference from \(T(d\omega)\)
is bounded by a constant times the mass in the larger balls.
This tends to zero since the mass measure of an integer rectifiable
two-current has no atoms. Thus \(\partial T=0\).

For flat continuity take \(D\) containing the compact image in
its interior, so short geodesics between nearby values stay in \(D\).
Fix the neck radii. On the compact complement the geodesic homotopy
and its boundary cylinders have mass tending to zero by vertical
smooth convergence. The omitted necks have uniformly small mass
as the radii decrease. This proves continuity. The face identity
is the degree formula on each normalized component.

For a smooth projective variety \(X\) let \(E_\bullet^{\mathrm{hol}}(X)\) be the
subcomplex in which every label is holomorphic on the normalized
fibres, with matching node values. Write
\(\mathcal{A}_\bullet(X)=\operatorname{Sing}_\bullet\mathcal{Z}_1(X)\)
with the convention above. Pushing forward the normalized curves
as algebraic cycles defines a chain map
\[
 j\colon E_\bullet^{\mathrm{hol}}(X)\longrightarrow\mathcal{A}_\bullet(X).
\]
In fact in each target coordinate near a node the label has the
form \(c+F(u)+G(v)\), with \(F(0)=G(0)=0\), by the Laurent
expansion on the annulus. On the central fibre use the two Taylor
expansions. Bounds on the two outer circles bound the derivatives
of \(F,G\) uniformly on smaller disks. The source projections to the two coordinate disks are
each one-to-one on the open annulus, giving
area \(O(\epsilon^2)\) on the neck. The areas and hence the degrees
are bounded over a closed simplex. Integration is continuous and
injective on the compact union of the Chow spaces of these degrees
\cite[Remark~2.3]{LimaFilhoCycleMap}. Its inverse on the image in
the Hausdorff flat space is continuous. This proves Lawson
continuity. If \(i\) denotes inclusion and \(\operatorname{cl}\)
denotes integration, we have on chains
\begin{equation}\label{eq:trace-square}
          t i=\operatorname{cl}\,j .
\end{equation}
In degree \(r\) the induced map \(\operatorname{cl}_*\) is precisely
\(\Phi_{1,r+2}^{X}\) under the identification in the introduction.

\section{Lifting algebraic cycles to families of maps}\label{sec:lift}

\begin{theorem}\label{thm:lift}
Let \(X\) be a smooth projective complex variety. For every \(r\geq 0\) the map
\[
 j_*\colon H_r(E_\bullet^{\mathrm{hol}}(X))\longrightarrow
 H_r(\mathcal{A}_\bullet(X))=L_1H_{r+2}(X)
\]
is surjective.
\end{theorem}

There are two issues with representing a family of cycles by maps of curves.
A choice of normalizations on an open simplex can have several limits at
one boundary point. Even after resolving this ambiguity in the parameter
space, the maps between normalizations on a face have to extend across
further specializations, including components contracted in \(X\). We treat
these issues separately.

\subsection{Effective cycles and integral chains}

Fix a projective embedding and let
\(M=\coprod_{e\geq0}\operatorname{Chow}_{1,e}(X)\), the topological monoid of effective
one-cycles graded by their degree \(e\), and \(F=\operatorname{Sing}_\bullet M\).
Here \(F\) is a simplicial commutative monoid. The comparison for
the diagonal action of the cancellative Chow monoid
\cite[Proposition~1.3(i) and Theorem~1.4]{FriedlanderGabber}
gives a weak equivalence of simplicial abelian groups
\[
 (F\times F)/F\longrightarrow
 \operatorname{Sing}_\bullet\mathcal{Z}_1(X).
\]
The left side is group completion in each degree. By normalization
we may represent a class in degree \(r\) by \(a-b\) on the left
with all faces zero. Cancellation in the effective monoid gives
\(d_i a=d_i b\) in \(F_{r-1}\) for every face. For \(r=0\) this
condition is empty. Thus \([a]-[b]\) is a cycle in the \emph{free}
integral singular chain complex of \(M\). The chain map extending
pointwise addition sends it to the desired class. We may work with
any homologous integral cycle in each of the finitely many degrees
of the Chow monoid involved.

We use semialgebraic projection, compatible triangulation and Hardt
triviality \cite[Theorems~1.1, 1.10 and 1.17]{Coste}. In particular a
surjective semialgebraic projection admits continuous semialgebraic
sections on the members of a finite semialgebraic partition.

\begin{lemma}\label{lem:lift-chains}
Let \(P\) be a compact semialgebraic set with a finite semialgebraic
triangulation. For each open simplex \(S\) let \(b_S\colon S\longrightarrow K_S\) be
continuous and semialgebraic, with \(K_S\) compact and semialgebraic.
Every integral homology class of \(P\) is represented by a cycle of
semialgebraic singular simplices \(\lambda\) with the following property.
For every face \(T\) of the domain, including the domain itself,
\(\lambda(T^\circ)\) lies in one \(S\) and \(b_S\lambda|_{T^\circ}\) extends
continuously to \(T\).
\end{lemma}

\begin{proof}
Call such simplices admissible. Choose an ordering of the vertices of the fixed triangulation. We construct a replacement \(R_\sigma\)
for each ordered characteristic simplex \(\sigma\colon\Delta^m\longrightarrow P\), as a chain in
\(\Delta^m\) admissible after composition with \(\sigma\). On vertices use
the identity. Inductively require its boundary to be the alternating sum
\(D\) of the already constructed face chains included in \(\Delta^m\).
These requirements suffice, since coning successively in the parameter
simplices gives a chain homotopy to the usual simplicial comparison map.

If \(D=0\), take the zero chain for \(m>0\). Otherwise pair cancelling
occurrences in \(\partial D\) by equality of their parametrized maps.
Gluing one simplex per signed term of \(D\) along these ordered face
identifications gives a finite ordered \(\Delta\)-complex \(B\), a cycle \(d\)
of its characteristic simplices and a semialgebraic map
\(h\colon B\longrightarrow\partial\Delta^m\) with \(h_*d=D\). For \(m=1\) use the signed
vertices, whose total coefficient is zero. Such ordered quotients are
polyhedra after two barycentric subdivisions, as in
Section~\ref{sec:families}.

Extend \(h\) to the cone \(L=CB\) by straight segments to the barycentre,
obtaining \(H\colon L\longrightarrow\Delta^m\). For \(S=\sigma((\Delta^m)^\circ)\)
take the graph closure \(W\) of \(b_S\sigma H\) over \(L\setminus B\) in
\(L\times K_S\). Write \(p\colon W\longrightarrow L\) and \(A=p^{-1}(B)\). The induced
map \(W/A\longrightarrow L/B\) is a homeomorphism by compactness and bijectivity.
Both pairs are triangulable, so \(p_*\) is an isomorphism on relative
homology. Lift the relative class of the cone on \(d\) with boundary \(d\).
Represent the lift by a relative simplicial cycle \(z\) on \(W\), omitting
terms in \(A\), in a triangulation respecting \(A\) and the inverse images
of all open cells of \(B\). Then \(p_*\partial z\) represents \([d]\) in \(B\).

For use on \(B\), consider the subcomplex of semialgebraic singular chains
whose simplices carry each open face into a single open cell. Such a
simplex lifts to the characteristic simplex of the cell containing the
image of its interior. Indeed the lift on the interior has at each
boundary point a connected cluster set, by taking nested closures of
images of small connected interior neighbourhoods. This set lies in a
finite fibre, so consists of one point. Graph closure gives a continuous
semialgebraic lift. Each open face of the domain lifts into one open face
of the characteristic simplex, since the copies of a given open cell
there are disjoint and relatively open in its inverse image.
Denote this subcomplex by \(A_\bullet(B)\) and the \(p\)-skeleton
by \(B^p\). The characteristic maps induce a chain isomorphism
\[
 \bigoplus_{\dim e=p}
 \frac{A_\bullet(\Delta^p)}{A_\bullet(\partial\Delta^p)}
 \ \xrightarrow{\ \simeq\ }\
 \frac{A_\bullet(B^p)}{A_\bullet(B^{p-1})}.
\]
Indeed each basis simplex surviving on the right has interior in a
unique \(p\)-cell \(e\), and its characteristic lift is unique by
density. The corresponding maps for ordinary singular chains induce
isomorphisms on relative homology by excision. On a standard simplex
straight coning to its barycentre contracts the augmented subcomplex.
Induction on dimension now gives the comparison first on the boundary
of each simplex, then on the relative groups above, and finally on
\(B^p\) by the exact sequence of its skeletal pair. Thus the inclusion
of \(A_\bullet(B)\) induces an isomorphism on integral homology.

Thus \(d-p_*\partial z=\partial w\) for a chain \(w\) in this subcomplex
of \(B\). Set \(R_\sigma=(Hp)_*z+h_*w\). Its boundary is \(D\).
For an open face outside \(A\) the required extension is the \(K_S\)
coordinate on \(W\). On faces in \(A\), and on \(w\), use the characteristic
lifts just proved and admissibility of the terms of \(D\). This also
accounts for chains over the exceptional locus with integral coefficients.
\end{proof}

\subsection{Projective families realizing the normalizations}

For any fixed degree bound we construct finitely many projective families
of connected nodal curves over projective bases, with maps to \(X\).
Every integral curve within the bound occurs as the image of its smooth
normalization in one of these families. The choices giving normalizations
will be made on specified locally closed sets of parameters.

In degree \(e>0\) the integral locus of \(\operatorname{Chow}_{1,e}(X)\) is open, since its
complement is the union of the images of the proper addition maps for
positive splittings of \(e\). For an irreducible closed subset of that
locus let \(S\) be its projective closure. The reduced incidence in
\(S\times X\) has a unique dominating component \(Z\), with geometrically
integral generic fibre. Indeed distinct geometric components would
spread out after finite extension to distinct components of general
supports, and geometric reducedness follows in characteristic zero.
Apply \cite[Theorem~2.4(i), (iii), (vii)(b)]{deJong} to \(Z\longrightarrow S\) with
trivial group and empty marked subset. This gives a projective alteration
\(T\longrightarrow S\) and a projective semistable curve \(D\longrightarrow T\) mapping to \(Z\).
The generic map is the normalization after base change. Over a dense
open of \(T\) the fibres are smooth and the maps to the integral supports
are finite and birational, by spreading out finiteness and the generic
isomorphism on an open subset of the image. The excluded closed subset
has proper closed image in \(S\) by properness and generic finiteness.
Noetherian induction on the remaining integral locus gives the finite
collection.

We may stabilize these maps over \(T\) itself. Embed \(D\) in
\(\mathbb{P}^N_T\) and combine the embedding with its map to \(X\). This is
a family of stable maps to \(X\times\mathbb{P}^N\). Push it forward under
projection to \(X\) by \cite[Theorem~3.6, Case~I, and Lemma~3.7]{BehrendManin},
using one vertex with no markings and positive projected degree. This
operation commutes with base change and preserves the smooth
normalization fibres. The projected degree is positive also in
genera zero and one. The resulting family is
projective, since the relative dualizing sheaf tensored with the pullback
of \(\mathcal{O}_X(3)\) has positive degree on every component
\cite[Tags~0E6R and~0D2N]{Stacks}. In particular
we may embed each total space in a fixed projective space.

These families have the required analytic local models
\(uv=t(b)\) over a base parameter \(b\) by \cite[Tag~0H8M]{Stacks}.
On compact smooth pieces use tubular projection to the central embedded
surface, extended a little beyond each boundary circle. The local smooth
graph charts and compactness make this projection a diffeomorphism on
the corresponding pieces for nearby parameters. On collars interpolate
by short geodesics with the plumbing trivialization. The two projections
converge with all fibre derivatives to the same identification, so the
interpolation remains a diffeomorphism on smaller collars. This works
also after continuous base change. The maps are holomorphic along
the fibres. The flat continuity argument and the inversion on
bounded Chow spaces in Section~\ref{sec:families} use only these
local models and the holomorphic labels. Thus the effective
pushforwards are continuous before any face prescriptions are made.

\subsection{Extension of the maps on a face}

Let \(T\) be a closed parameter simplex with interior \(U\).
Let \(D\) and \(B\) be pullbacks of the preceding projective
families. Assume that \(D\) has a fixed labelled dual graph over
\(U\). Separate the persistent nodes as in Section~\ref{sec:families}
and let \(A\) be the closed specialization over \(T\) of one labelled
normalized component, with finite identification
\(\nu\colon A\longrightarrow D\). In particular \(A\) is smooth
and connected over \(U\). Write \(a\colon A\longrightarrow X\)
and \(b\colon B\longrightarrow X\) for the labels. Assume \(b\) is
stable of positive degree on every fibre and is the normalization
of an integral image over \(U\).

\begin{lemma}\label{lem:lift-extension}
Suppose that over \(U\) there are degree \(e>0\) holomorphic coverings,
possibly ramified, \(h_t\colon A_t\longrightarrow B_t\) with \(a_t=b_t h_t\).
They extend uniquely to a continuous map \(h\colon A\longrightarrow B\) over \(T\),
holomorphic on each fibre. The sum of the degrees over each normalized
component of every target fibre is \(e\).
\end{lemma}

\begin{proof}
Over \(U\) the maps are unique and continuous. At a smooth image point
the lift is forced by compactness and uniqueness. At any other point
take disjoint neighbourhoods of the finitely many inverse points in
\(B_t\). A sufficiently small continuing source disk maps into their
union for nearby parameters by properness. Connectedness and a general
point in that disk determine the neighbourhood.

Fix \(t_i\in U\) tending to \(t_0\in\partial T\) and use subscripts \(i,0\)
for the fibres. Fix projective embeddings of the two original total
spaces. In their ambient product consider the integral images of
\((\nu_i,h_i)\). Their normalizations are \(A_i\) since
\(\nu_i\) is generically injective. Their Segre degrees are bounded by
\(\deg D_i+e\deg B_i\). Here degrees are taken with respect to the
fixed projective embeddings. The finitely many projective flat
families have bounded fibre degree in these embeddings. Apply the preceding construction of projective
families to integral curves in this product and take a convergent
subsequence of parameters in one compact base. The resulting nodal
limit \(Z_0\) of smooth curves \(Z_i\) has projections to \(D_0,B_0\) by
closedness of the fibre conditions. On \(Z_i\) these projections are
\(\nu_i p_i,h_i p_i\) for isomorphisms \(p_i\colon Z_i\longrightarrow A_i\).

The first projection lifts to \(p\colon Z_0\longrightarrow A_0\). To see this,
pass to a Hausdorff limit of the graphs of \(p_i\) in the product of the
compact total spaces. Every point of \(Z_0\) is approached from \(Z_i\) by
plumbing, and its possible images lie in a finite fibre of \(\nu_0\).
Choose disjoint neighbourhoods of the possible images. By compactness,
the image of a sufficiently small chart about the point lies in
their union for all large \(i\). Its slices are connected disks or annuli. Two distinct
limits would require both neighbourhoods to be met for every large \(i\)
by Hausdorff convergence. Thus the limit is a continuous graph, with
convergence along every converging sequence of source points. The lift
is holomorphic on normalizations by the local branch coordinates and
removable singularities. Write \(q\colon Z_0\longrightarrow B_0\) for the other
projection. Then \(a_0p=b_0q\).

For \(p\) and \(q\) the total degrees over each target component are \(1\)
and \(e\), respectively. Continue a general smooth point of that component
avoiding the images of nodes, contracted components and ramification
points. Its inverse points persist in disjoint regular disks by the
argument principle, and compactness excludes further inverse points.
This count takes place on the curves themselves, even for target
components contracted by their labels in \(X\).
Moreover each fibre of \(p\) is connected. A separation would give
disjoint open neighbourhoods of its two parts containing the whole
inverse image under \(p_i\) of a sufficiently small continuing disk or
plumbing neighbourhood for large \(i\). Both would be met, contradicting
connectedness of that inverse image under the isomorphism \(p_i\).

Consequently each normalized component of \(A_0\) has exactly one
component above it mapping isomorphically on normalizations. Over a
smooth point there is just one branch on these components, and over
a node there are two, counting a self-node twice. The fibre is
connected. Over a node the two branches therefore meet directly
or are joined by a connected union of contracted components, since
each branch has just one point available for attachment. Thus any
maximal connected contracted subcurve \(K\) has two attachments
over a node and one over a smooth point.
The arithmetic genera of \(Z_0\) and \(A_0\) agree by smoothing.
In the formula for the arithmetic genus as
the sum of the normalized genera and the first Betti number of the dual
graph, each added tail or replacement of an edge contributes precisely
the arithmetic genus of \(K\). All these contributions vanish. Thus
each \(K\) is a tree of smooth rational curves.

We claim that \(q\) is constant on \(K\). Two restrictions on the limiting
map are useful. First, a point on a nonconstant normalized component
mapping to a target node must be a branch of a source node. Otherwise
in a target chart \(uv=s_i\) with \(s_i\ne0\) take the coordinate which
is nonconstant on the limiting image branch. On a regular source disk
the limiting function would have an isolated zero while the approximating
functions have none. Second, across such a source node there cannot be
a connected subcurve attached only there and mapped constantly to the
target node. A small circle on the nonconstant branch bounds on the
other side in the smoothing a compact surface with just that boundary,
obtained by plumbing the subcurve to the circle. For a small enough
circle the entire region maps into the node chart by compactness.
The chosen coordinate is nonvanishing there on the smooth fibres, so
has winding number zero on the boundary. Its limiting winding number
is, up to sign, the positive order of the zero.

If \(q\) were nonconstant on a component of \(K\), its image would be
contracted by \(b_0\) and would have rational normalization by
Riemann--Hurwitz. Stability gives at least three distinct node branches
on this normalization. Their inverse points give at least three
incident edges by the first restriction. Add an external leaf at
each attachment of \(K\), and take the smallest subtree containing
the external leaves and all vertices nonconstant for \(q\).
Consider an edge at such a vertex lying over a target node.
If it were removed, the discarded branch would contain only
components constant for \(q\), with no external leaf. Its unique
attachment maps to the target node, so the entire connected branch
maps to that node. This contradicts the winding number calculation.
Thus every nonconstant vertex retains at least three edges.
All other nonexternal vertices have valence at least two by
minimality. A tree with at most two leaves has no vertex of
valence three or more. This proves the claim.

By the quotient property \(q=h_0p\) with \(h_0\) continuous, holomorphic
on normalizations and of total degree \(e\) over each target component.
Lifting points by \(p_i\) and using compactness proves \(h_i(x_i)\longrightarrow h_0(x)\)
whenever \(x_i\longrightarrow x\) along this subsequence. In particular the first
restriction applies to \(h_0\) itself.

For fixed central fibres and labels, only finitely many such \(h_0\) can occur.
On a component of nonconstant \(X\)-image, an inverse germ over a general
image point determines the map and there are finitely many choices.
For a nonconstant map into a component contracted by \(b_0\), every
inverse point of a node branch is a source node branch. For a rational
target normalization choose three such target points as \(0,\infty,1\).
The zero and pole divisors have bounded degree and finite support among
the node branches, and a preimage of \(1\) determines the scalar.
A positive-genus contracted component has at least one node branch by
connectedness and positive total degree. Fix one of its possible
preimages. Pullback on holomorphic differentials multiplies the squared
\(L^2\) norm by the degree, at most \(e\). By Hodge decomposition the
integral maps on first cohomology are therefore bounded and form a
finite set. A fixed nonzero holomorphic differential has only finitely
many pullbacks as a differential. A local primitive vanishing at the
fixed target point is a positive power of a local coordinate. Its
composition with the map is determined by the pulled-back differential
and its initial value, giving finitely many possible germs. Finally
values on connected constant subcurves are fixed by adjacency.

At any \(x\in A_0\) the cluster set from \(A|_U\) is connected. Indeed a
nested basis of disk or plumbing neighbourhoods over small balls in \(T\)
has connected intersections with \(A|_U\), since projection is open with
connected nonempty slices over a connected base. Intersect the nested
compact closures of their images. By the subsequence argument this
connected set lies in the finite set of possible values just proved.
It is a singleton. The graph closure over \(T\) now projects bijectively
onto \(A\) and is compact, proving the assertion.
\end{proof}

\subsection{Assembly over the parameter faces}
The chains on the parameter space are now chosen before the maps
between the corresponding families. In particular every shared
parameter face has a single choice of target normalizations.

\begin{proof}[Proof of Theorem~\ref{thm:lift}]
Fix a degree \(e_0\geq0\) and work in
\(P=\operatorname{Chow}_{1,e_0}(X)\). Write an effective cycle as
\(\sum_\ell m_\ell[D_\ell]\) with distinct integral curves \(D_\ell\).
Order the summands and choose a parameter giving each normalization in
the finite collection of stabilized families. These are semialgebraic
choices by the algebraic addition maps and the specified normalization
loci. Choose a triangulation on whose open simplices the degrees,
multiplicities and families are fixed and the parameters vary
continuously and semialgebraically. Use the tuple of parameters for
\(b_S\) in Lemma~\ref{lem:lift-chains}, with target the product of the
compact bases. The zero cycle uses the empty tuple. Pull back the
families by the extended tuples on each closed simplex and separately
on each face. The weighted pushforward agrees with the prescribed
cycle on the closure by continuity. No degree of an alteration enters
the coefficients.

Pair cancelling boundary occurrences by equality of parametrized
simplices, expanding integral coefficients into signed copies.
This gives a finite ordered \(\Delta\)-complex. On each open cell
consider the restrictions from all incident simplices, including
different face embeddings of the same simplex. Stratify the cell
simultaneously for these finitely many restrictions so that the dual
graphs, component degrees and assignments to image curves are fixed.
Indeed the generic nodes, branches and components spread out after
a finite \'etale cover of a dense open in each irreducible algebraic
base. The normalized components there are smooth and proper of
constant degree. Noetherian induction and semialgebraic projection
for the incidence with each image curve give the required strata.

Triangulate compatibly with these strata and the old open cells.
Each new open simplex is contractible, so the finite local systems
of nodes, branches and components can be labelled there.
On each new simplex use the characteristic lift of
Lemma~\ref{lem:lift-chains} to pull back the families of the old
cell containing its interior. Use the same restrictions on every
occurrence of a given face. The old cycle class has a unique simplicial
representative in top degree in this triangulation, since there are
no simplices of higher dimension. Its local coefficients are the
original signs, transported by the orientations on the old top cells.
Pushing the representative to \(P\) preserves the class over
\(\mathbb{Z}\).

Choose the generators in increasing order of the dimension of
the parameter simplex. For each distinct image curve on its open
simplex use one normalization family with its chosen extension
over the closure. All incoming occurrences use that same generator
with all its face prescriptions. Multiplicities enter
as coefficients.

On an open face discard the normalized
components constant in \(X\). Each remaining component maps uniquely
to the chosen normalization of its image, with degree equal to its
pushforward multiplicity. Extend this map over the closed face by
Lemma~\ref{lem:lift-extension}. In this closed incidence a target
component \(Q\) on a smaller face still receives the full degree
\(e\), even if its label has become constant. Discarding \(Q\)
concerns only the next face prescription. If \(Q\) maps to a
further normalization \(R\) with degree \(f_Q>0\), then
\[
 \sum_{P'\to Q}\deg(P'\longrightarrow R)=e f_Q ,
\]
where the sum runs over the normalized components covering \(Q\).
This follows by counting over a common regular disk in \(R\).

Fix a flag and a component with nonconstant label on the
smallest open face. At every intermediate step its image also
has nonconstant label, so it lifts uniquely to the indicated
normalized component there. To extend this lift over the closed
face, take the closure of its graph. The possible values at any
point lie in a finite fibre of the partial normalization. They
form a connected set by the disk and plumbing argument at the
end of Lemma~\ref{lem:lift-extension}. Hence the lift extends
uniquely. Applying this argument successively gives a composite
on the closed specialization. It agrees with the direct map on
the open face by uniqueness of the lift to the final normalization,
and hence everywhere by density, even on components that become
constant in \(X\) in the limit. A component discarded on an open
face remains fibrewise constant on its whole specialization by
continuity.

On a fixed open stratum the degree on each normalized source
component is locally constant. On a nonconstant branch lift through
persistent target nodes as above and continue a general regular value
on each component separately. A component constant at the central parameter stays
constant nearby, since its image then lies in a small coordinate
neighbourhood of the target curve (or a node chart), which contains
no complete curve.

At a persistent node of the target the inverse points on a
noncontracted normalized component are among the separated source
node branches. This follows by the isolated-zero argument in
Lemma~\ref{lem:lift-extension}, approaching the stratum from the
smooth interior of the incidence. On the stratum these branches
stay disjoint. The argument principle on small circles around them
shows that their assignment to a fixed target branch and their
multiplicities are locally constant. Keep a mark reaching a node
on its indicated branch, including both distinguished node branches
from the outset. The dual graph and the degrees on its components
are fixed on the stratum. Thus each maximal connected union of
contracted components has a fixed set of attaching branches.
Whether its common image is a node is determined on any one of
the adjacent noncontracted branches. Mark the images at all
attachments as in Section~\ref{subsec:marks}, without choosing a
lift of the contracted subcurve.

On a closed incidence take the source nodes, the inverse images
of target nodes and the critical points on the remaining smooth
locus, including contracted components there. Their union is closed
by the regular charts and Cauchy estimates. Its image is compact
and finite on each fibre. Section~\ref{subsec:marks} now supplies
the marks on all descending flags and the full systems of inverse
disks, also over components contracted in \(X\).

Finally sum the chosen families on the top simplices with the
orientation signs and multiplicities \(m_\ell\). For each image
curve \(D\) of multiplicity \(m_D\) on a paired face, write
\(\widetilde D\) for its normalization on the open face. On
either side the coefficient before the boundary sign is
\[
  \sum_\ell m_\ell
    \sum_{P'\to\widetilde D}\deg(P'\longrightarrow\widetilde D)
       =m_D ,
\]
where \(P'\) runs over normalized components of the specialization
of the \(\ell\)-th family covering \(\widetilde D\). This is
the coefficient of \(D\) in the specialized pushforward cycle.
The generators agree with all their face prescriptions, so opposite signs
give cancellation over \(\mathbb Z\). The sum is therefore a cycle of
\(E_\bullet^{\mathrm{hol}}(X)\), and its image under \(j\) represents the
original class.
\end{proof}

\section{Relative replacement by holomorphic maps}\label{sec:replacement}

In this section \(X\) is a smooth projective rationally connected
complex variety of positive dimension. We use the finite diagrams, closed incidences and
downward propagation of marks in the definition of \(E_\bullet(X)\).
All orders at a node are measured on the two branches of the
normalization. A neighbourhood of a marked set is open in the total
space of the family. Holomorphy on it is required in the curve variable,
with matching values at a node. No differentiability in the parameter
is required.

\begin{definition}\label{def:replacement}
For \(s\geq0\), the property \(\mathcal{R}_s(X)\) is the
following requirement on all finite diagrams of parameter
dimension at most \(s\).
Let a finite diagram in \(E_\bullet(X)\) have labels holomorphic in
neighbourhoods of all its marks, including the nodes. Fix a possibly empty subdiagram
in \(E_\bullet^{\mathrm{hol}}(X)\), closed under the face prescriptions.
There are a compatible subdivision \(S\), an integral chain map \(Q\)
on the diagram with values in \(E_\bullet^{\mathrm{hol}}(X)\), and a
degree-one operator \(P\) with values in \(E_\bullet(X)\) such that,
with the inclusion of the holomorphic subcomplex understood,
\[
                  \partial P+P\partial=Q-S .
\]
On the prescribed subdiagram \(Q=S\) and \(P\) is holomorphic.
The property \(\mathcal{R}_s^{\mathrm{abs}}(X)\) imposes this
requirement only when the prescribed subdiagram is empty.
\end{definition}

The difficulty in this definition is simultaneous extension over
all closed faces. We separate the analysis on a single family from
the compatibility of the auxiliary choices. For smooth bundles
without prescribed faces we shall use the single family construction
directly in Section~\ref{sec:surface-traces}.

The preliminary operation below is separate from the relative assertion.
In particular, its restriction to a holomorphic diagram need only
preserve holomorphic germs at the marks.

\begin{lemma}\label{lem:preparation}
On any finite diagram there is a prism \(D\) with
\(\partial D+D\partial=h-\operatorname{id}\), where every label
of \(h\) is locally constant in the curve variable near its marks.
On a subdiagram initially holomorphic near the marks, the prism
has holomorphic germs there throughout.
\end{lemma}

\begin{proof}
On the finite parameter polyhedron \(T\) obtained by identifying
corresponding faces, the marked images and the values of the discarded
pieces form a compact subset of \(T\times X\) with finite fibres.
We construct a common postcomposition for each parameter.
At each \(t\in T\), take pairwise disjoint coordinate balls of a
common radius \(r\) centred at the finitely many values. Use translates
of a finite atlas on relatively compact subcharts, with a common
bi-Lipschitz bound \(L\) for the coordinates. For any small
\(\eta>0\), the balls of radius \(\eta r\) contain all marked values
at nearby parameters, by compactness. Take finitely many such patches.
Refine by vertex stars with at most \(m+1\) simultaneous open stars,
where \(m=\dim T\). Choose continuous weights supported inside these
stars, with the interiors of their value-one sets covering \(T\).

Compose the contractions in order of increasing radii \(r_j\).
In a ball of the \(j\)-th patch use
\(z\mapsto(1-u\lambda_j(t)\chi(|z|/r_j))z\), with \(0\leq u\leq1\),
where \(\lambda_j\) is its weight and the smooth cutoff \(\chi\)
is one up to \(1/2\) and zero near \(1\). Extend by the identity.
If the accumulated displacement of a marked value is \(a\), the next
displacement is at most \(L(\eta r_j+La)\). Thus before each active
step the coordinate distance from the relevant centre divided by
\(r_j\) is at most
\(\eta(1+L^2\sum_{i=0}^{m}(1+L^2)^i)\).
Choose \(\eta\) so this is strictly less than \(1/2\). The estimate
is uniform on the finite cover. Every step is holomorphic near the
moving marked values, and one step is a complete contraction on a
neighbourhood. Compose these homotopies in succession. Postcomposition commutes
with all incident maps, preserves fibrewise constancy on discarded
components and multiplies neck areas by a uniformly bounded factor.
The usual triangulation with time
first gives the asserted prism.
\end{proof}

\subsection{Interpolation in a degenerating disk}\label{subsec:disk-interpolation}

We shall use two relative extension arguments. Consider a simplex of
dimension \(n\), with a bound \(m\geq1\) for the number of marked
occurrences in a fibre, including both branches of every node.
Fix an integer \(l\geq1\). On an open \(a\)-face give each occurrence
weight \(l(2m)^{n-a}\), adding weights at coincident points on a
normalized branch. An extra homotopy parameter does not change the
weights. The sum of the weights approaching a point from any strictly
larger face is less than the weight of a single occurrence there.

Work on small closed parameter patches in a regular disk or a plumbing
\(uv=\tau\) in the unit bidisk, with \(|\tau|\leq1/4\). Shrink the
patch so all relevant marks are in a smaller interior and none meet
the boundary. In the regular disk use its coordinate, and in the
plumbing project the marks by \(u+v\). There is a continuously varying
monic polynomial of fixed degree vanishing at these projected points
to at least their weights, with coincidences counted. Indeed, take
degree at least the maximum total weight. The admissible coefficient
vectors form closed affine subspaces and vary lower semicontinuously.
To see this, pass along a convergent sequence to a fixed stratum and
then to a convergent list of roots. In the same stratum use multiset
continuity. From a larger face the limiting product divides every
admissible polynomial at the limit, by the weight inequality and the
closed support condition. Multiply the moving products by the fixed
quotient to approximate any prescribed admissible polynomial.
One may prescribe the polynomial at the central parameter, placing
all extra roots at the central mark. Shrinking then keeps every root
in the chosen interior.

We also need to extend holomorphic functions subject to the prescribed
branch orders. In the plumbing use the fixed Banach space of expressions
\[
             c+F(u)+G(v),\qquad F(0)=G(0)=0 ,
\]
where \(F,G\) belong to the disk algebra. For \(\tau\neq0\) this
description is unique by Laurent expansion. On \(|u|=1\) the negative
part is bounded by the supremum of the function times
\(\sum_{j\geq1}|\tau|^j\), using the opposite circle to estimate the
coefficients. The analogous estimate on \(|v|=1\) gives uniform
equivalence of the norms. At zero these are two disk functions with
matching values at the origin.

The closed subspaces defined by the orders above are lower
semicontinuous in this Banach space. For a sequence from a higher
stratum, let \(N\) count the weighted occurrences approaching the
node, and let \(R(z)=\prod_i(z-u_i-v_i)\) for these occurrences
with repetitions. On the limiting axes divide the given pair by
\((u+v)^N\). Both quotients vanish at zero by the strict inequality,
so they still match. Extend this pair by its disk algebra expression
and multiply on the nearby fibres by \(R(u+v)\). The resulting
functions converge in the indicated norms by the outer-circle
estimates. If the node persists along the sequence, work separately
on each branch. Let \(P_i\) be the product of the linear factors
of all the marked points on that branch, with their weights,
including the factor at the origin. After passage to a subsequence
\(P_i\to P\), and the limiting branch function \(f\) is divisible
by \(P\). The functions \(P_i(f/P)\) converge to \(f\) and vanish
at the origin on both branches. The quotients themselves need
not agree there.

For clusters away from the node in a smoothing, choose a projection
\(u+\gamma v\) separating their distinct limits, unramified there
and separating them from the origin. If the limiting plumbing
parameter is nonzero, omit the node factor and treat all clusters
in this way. Correct the remaining jet errors by Hermite
interpolation in this projection,
before multiplying by the node factor when present. Its coefficients
tend to zero, since divided differences at coalescing points are
Cauchy integrals on fixed circles and the limiting functions vanish
to the accumulated orders. The same argument in a single coordinate
works on a regular disk. These sequential arguments suffice by
passing to subsequences in the finitely many strata.

For either extension fact the selection argument is as follows.
Replace the admissible sets on a closed set of prescribed parameters
by their given continuous singletons. Lower semicontinuity persists.
Local constant choices and a parameter partition of unity first give
a continuous section at distance less than one from the admissible
sets. From one at distance less than \(2^{-j}\), choose local vectors
in the admissible sets at the centres of patches, within \(2^{-j}\)
of the old value there. Shrinking the patches and averaging gives
error less than \(2^{-j-1}\) and change at most \(2^{1-j}\).
The uniform limit is admissible. This proves relative extension,
also for vector-valued functions.

\subsection{A relative construction on a single family}\label{subsec:single}

Let \(B\) be a compact polyhedron and \(A\subset B\) a subpolyhedron.
Consider a family of plumbed curves over \(B\), possibly disconnected,
with a label \(s\) satisfying the regularity conditions of
Section~\ref{sec:families}. We assume that the marks have closed
support and form continuous multisets of bounded cardinality on
the open simplices of a finite triangulation compatible with \(A\).
In the branch orders of Section~\ref{subsec:disk-interpolation} take
\(n=\dim B\) and a common bound \(m\) over the whole triangulation.
The label is holomorphic near the marks and on all fibres over \(A\).
We construct a relative deformation in which a disk with
coordinate \(\zeta\) in the unit disk \(\mathbb{D}\subset\mathbb{C}\) may be replaced by
\[
       H(\zeta,\mu/\zeta),\qquad
       H\colon \mathbb{D}\times\mathbb{P}^1\longrightarrow X
       \ \text{holomorphic}.
\]
For \(\mu\neq0\) subtract the sphere \(w\mapsto H(0,w)\).
For \(\mu=0\) use \(H(\zeta,0)\) without subtraction. A disk is
called active at the parameters where \(\mu\ne0\). Over the
closure of each such locus we choose a closed coordinate disk.
All these disks are pairwise disjoint and avoid neighbourhoods
of the marks and nodes. The deformation fixes the prescribed jets
of \(s\). We allow the linearized operator to have nonzero cokernel.
For the case of vanishing first cohomology on smooth families see
\cite[Lemma~3.1]{HuWuHodge}.

If some disks already carry such expressions, we impose regularity
of \(s\) on the original curves away from their cores. On each
core we use the graph of \(\zeta w=\mu\) with the indicated
subtraction. The positive family extends over each closed simplex
by retaining the limiting spheres. The signed sum is continuous
in the flat topology on the original parameter space.
Over \(A\) the main maps and the subtracted spheres are holomorphic.
The existing scales are fixed there and may be positive. The new
scales and the displacement vanish on \(A\).

\smallskip
\noindent\textit{Linearization and principal parts.}
By \cite[Proposition~3.5]{DuGuoXie}, near any point of \(T_X\),
including a zero vector, there is a holomorphic family
\(G(w;x,b)\) of spheres with \(G(0;x,b)=x\) and
\(\partial_wG(0;x,b)=b\). We use finitely many relatively compact
charts for the jets involved below. On the pullback tangent bundle
\(s^*T_X\) take a smooth
vertical local addition \(\Phi(z,q)\), holomorphic in \(q\), with
value \(s(z)\) and derivative the identity at \(q=0\)
\cite[Lemma~4.1]{DuGuoXie}. Near the marks take it holomorphic in
both variables. Indeed, in a target chart \(\psi\) the inverse
addition is \(d\psi_{s(z)}^{-1}(\psi(y)-\psi(s(z)))\).
Average these inverses using parameter weights on patches with
separate disks about their central marks, then invert. Shrink the
marked region and blend with the exterior inverse additions away
from it. The fibre differential of each addition along the zero section
is the identity.

The linearization at zero of
\((\partial_q\Phi)^{-1}\bar{\partial}[\Phi(z,v(z))]\)
is a Dolbeault operator \(D\) by \cite[Lemma~4.2]{DuGuoXie}. In \(D\)-holomorphic frames the
equation has the form \(Dv+R(z,v)=0\), with \(R_q(z,0)=0\).
Near the marks \(R\) vanishes identically in the holomorphic frames.
Such frames on regular disks vary continuously with the parameter
by solving the matrix equation for a frame with the Cauchy--Green
operator on a sufficiently small disk.

We specify the neighbourhoods used in twisting. First reserve a
small regular open disk in every component away from the marked
and inherited disks. Work on finitely many closed parameter
patches, with slightly larger patches on which the disks persist.
After shrinking the reserved disks, take neighbourhoods \(U_0,U_1\)
of the marked locus with \(\overline{U_0}\subset U_1\), where the
addition is holomorphic on \(U_1\) and its closure misses all the
reserved and inherited disks. Only the disks of patches on which
they are defined enter this condition. The choices are possible by
compactness and the closed graph property.

Locally in the parameter twist the displacement bundle at the marks.
On a protected disk use the monic polynomial constructed above as
the transition to the exterior frame, evaluating it at \(u+v\)
in a plumbing. Choose the roots and \(|\tau|\) so small that the
polynomial is invertible on both outer collars. For instance roots
of modulus less than \(r/8\) and \(|\tau|<r^2/16\) suffice where
\(|u|\) or \(|v|\) is at least \(r/2\). The twisted frame is an
abstract frame also at a zero of this multiplier. Multiplication
maps its sections to the original bundle with the required vanishing.
On the two axes the multiplier is nonzero away from its finite
divisor. In the inner frame the operator is ordinary \(\bar{\partial}\).
Take the inner disks and all zeros of the multipliers, including
the additional roots of the polynomials, strictly inside \(U_0\).
For this purpose first fix the neighbourhoods, then choose the
central roots and shrink the parameter patches. In a plumbing,
\(|u+v|\) and \(|uv|\) small force both \(|u|\) and \(|v|\) small.
All subsequent cutoffs, principal parts and auxiliary disks are
supported outside a fixed neighbourhood of \(\overline{U_0}\)
contained in \(U_1\).
The right inverses below are applied to untwisted forms zero near
\(\overline{U_0}\). Use the inverse multiplier outside \(U_0\)
and extend by zero inside. These operations are bounded uniformly
on the finitely many compact patches. In particular there is no
division of an arbitrary form at an auxiliary zero.

\smallskip
\noindent\textit{Right inverses at a nodal fibre.}
Write \(\mathcal{E}_b\) for the local twist on the fibre \(C_b\)
and \(D_b^{\mathrm{tw}}\) for its Dolbeault operator. In a reserved
regular disk take a centred coordinate \(\zeta_i\), a holomorphic
frame and a smooth cutoff \(\chi_i\) supported in the disk and
equal to one near its centre. For a vector \(B_i\) in this frame set
\[
 P_i B_i=(\bar{\partial}\chi_i)B_i/\zeta_i
\]
on the cutoff annulus and extend by zero. We call this map a
principal-part column.

Fix a parameter \(b_0\). At each node of \(C_{b_0}\) choose
a plumbing chart \(uv=\tau_\nu(b)\), with node index \(\nu\).
Excise \(|u|,|v|<r_\nu\) and denote the remaining bordered
surface by \(\Sigma_b\). Take the closed excisions and thin
exterior collars inside \(U_0\), in the inner frames of the
twist. After shrinking the patch we have
\(|\tau_\nu|<r_\nu^2/2\) for every \(\nu\).
Use smooth metrics in fixed local identifications of the bordered
surfaces and bundles, preserving the angular coordinates and inner
frames on the collars. One can identify nearby bundles by projection
in a trivial bundle and interpolate with the prescribed
identifications on smaller collars, since the maps agree at \(b_0\).
The identifications are continuous in all vertical smooth norms.

\begin{lemma}\label{lem:node-inverse}
On a sufficiently small parameter neighbourhood of \(b_0\) one
can choose finitely many principal-part columns in the reserved
disks, with continuously varying centres, frames and cutoffs, such that
\[
              D_b^{\mathrm{tw}} V+\sum_i P_i B_i=f
\]
admits a linear solution operator for \(L^4\) forms \(f\) zero
on \(U_0\). Its sections extend holomorphically through the
excisions in the inner frames, with matching values at each
unsmoothed node. For \(\mathbf{B}=(B_i)_i\) the estimate is
\[
 \|V\|_{W^{1,4}(\Sigma_b)}+\|V\|_{C^0(C_b)}+|\mathbf{B}|
         \leq C\|f\|_{L^4(\Sigma_b)} .
\]
The constant is uniform as any subset of the nodes smooths.
If \(f\) varies continuously in \(L^4\) under the identifications
of the bordered surfaces, then \(V\) varies continuously in
\(W^{1,4}\) there and is continuous on the total family. The
coefficients \(\mathbf B\) depend continuously on the parameter.
\end{lemma}

\begin{proof}
Let \(\nu_0\colon\widetilde{C}\longrightarrow C_{b_0}\) be the
normalization and \(Z\) the reduced divisor of the preimages of
the nodes. On each component use the bundle
\(\mathcal{F}=\nu_0^*\mathcal{E}_{b_0}(-Z)\).
On a smooth compact curve the Dolbeault operator from \(W^{1,4}\)
to \(L^4\) is Fredholm, with cokernel the first cohomology of
the bundle. We use the usual elliptic regularity and Fredholm
theory for the smooth components \cite[Appendices~B and~C]{McDuffSalamon}.
By Serre duality a column pairs with a section of
\(\mathcal{F}^\vee\otimes\omega_{\widetilde{C}}\) by evaluation
at its centre, up to a nonzero scalar, by the residue formula.
Here \(\omega_{\widetilde{C}}\) is the canonical bundle. Evaluations
in the reserved open disk separate these sections by the identity
theorem. Finitely many suffice by finite dimensionality.
Thus the augmented operator is onto on the normalization in
this further twist.

Use the closed subspace of \(W^{1,4}(\Sigma_{b_0})\) whose traces
extend holomorphically over the excised disks with matching values
at their centres. Extend any \(L^4\) form on \(\Sigma_{b_0}\)
by zero over the disks. It lifts to the further twist since
it vanishes near \(Z\). Solving there and mapping back prescribes
zero at both preimages of each node. This proves surjectivity on
the bordered surface. In the kernel, sections with all column
coefficients zero extend to holomorphic sections on the compact
normalization. In fact the inside and outside traces agree, so
the distributional Dolbeault derivative has no term on the
circles. Projecting the kernel to the finite-dimensional space
of coefficients now proves its finite dimensionality. It is
complemented, so the central operator has a bounded right inverse
\(S_0\).

To identify the domains, write \(x_j,y_j\) for the Fourier
coefficients on the \(u\)- and \(v\)-circles in the inner frame
at one node, with \(r=r_\nu\) and \(\tau=\tau_\nu(b)\).
The condition for holomorphic extension across the excision is
\[
 x_0=y_0,\qquad
 x_{-j}=(\tau/r^2)^j y_j,\qquad
 y_{-j}=(\tau/r^2)^j x_j \quad(j>0).
\]
These equations follow by substituting \(v=\tau/u\)
in the Laurent series. Conversely the common constant and the
two strictly positive series in \(u/r,v/r\) give the extension.
The negative series converge smoothly on the boundary. Removing
them leaves continuous disk traces with no negative modes, whose
Poisson extensions are holomorphic. For \(\tau=0\) this gives
two disks with a common value.

Let \(\gamma\) be the trace operator. For
\(\boldsymbol\tau=(\tau_\nu)_\nu\), define \(C_{\boldsymbol\tau}\)
on boundary traces by the two negative Fourier series above, with
zero constant and positive modes. At each node the \(C^1\) norm
of this correction is bounded by the supremum norm of the traces times
\[
 C\sum_{j\geq1}(1+j)(|\tau|/r^2)^j\leq C'|\tau|/r^2 .
\]
Extend this smooth correction constantly in the radial direction
times a fixed collar cutoff equal to one at the boundary. Denote
that extension by \(E\). By the embedding of \(W^{1,4}\) into
\(C^0\) on the fixed bordered surface, \(E C_{\boldsymbol\tau}\gamma\)
is bounded on \(W^{1,4}\), tends to zero in operator norm at the
central fibre, and varies in operator norm by uniform summability.
Its square is zero since \(\gamma E\) fixes the corrections and
they have only negative modes. Hence
\(J_b=1+E C_{\boldsymbol\tau}\gamma\) carries the central domain
onto the new one with inverse \(1-E C_{\boldsymbol\tau}\gamma\).
If there are no nodes, use \(J_b=1\).

Continue the chosen columns in regular charts and write \(L_b\)
for the augmented operator on \(\Sigma_b\). In the fixed
identifications \(A_b=L_b(J_b\oplus1)\) varies in operator norm
from the central domain with its vector factors to \(L^4\).
Indeed the coefficients of the first-order operator and the
columns vary continuously there. Shrink the patch until
\(\|A_bS_0-1\|<1/2\). The right inverse
\[
           (J_b\oplus1)S_0(A_bS_0)^{-1}
\]
is then uniformly bounded and continuous. The extensions have
the stated supremum bound by the maximum principle. On
\(|u|,|v|\leq\eta<r/2\) the sum of the two strictly positive
series is bounded by \(C(\eta/r)\) times the boundary supremum.
Away from the node continuity follows from the disk extensions,
including the boundary by continuity of Poisson extension in the
supremum norm. The matching traces give the equation across the
seams in the distributional sense. Since \(f\) vanishes on \(U_0\)
and the columns are supported outside it, the extended solution
is holomorphic on a collar of each seam.
\end{proof}

All estimates on the bordered surfaces are local in the base.
On the whole fibre we use only the supremum bound through the
necks. By construction every later preparation and every column
is disjoint from the excisions and their collars.

\smallskip
\noindent\textit{Simultaneous choice of centres.}
Apply Lemma~\ref{lem:node-inverse} on finitely many patches,
shrunk so that the local inverses are bounded on their closures.
The columns may first be moved slightly, keeping the original
cutoffs equal to one near all possible centres. On the fixed
annuli the column maps then change continuously in operator norm,
so the same perturbation argument applies. For each centre choose
a finite set of distinct nearby sections in the coordinate disk.
Triangulate the base at arbitrarily small mesh with a
uniform bound on the number of stars meeting each star. One can use
the ordered grid on \(0\leq x_1\leq\cdots\leq x_j\leq1\), triangulating
each grid cube by ordering the fractional parts. The induced face
grids coincide and the incidence bound follows from the finitely many
original simplices. Choose more sections per centre than this bound
times the maximum number of columns in a local right inverse.
On each closed star choose one such system of columns and select the
centres successively. By uniform continuity and the minimum separation
of the candidate sections, a centre already chosen on an intersecting
star excludes at most one section when the mesh and the required
separation are small. Small closed disks around the selected centres
are then disjoint wherever they occur together.
Assign a piecewise linear weight \(\alpha^{[j]}\) to the system
on each star \(j\), even if its set of columns is empty. Give each
column \(i\) of this system the weight \(\alpha_i=\alpha^{[j]}\).
Require the interiors of the sets \(\{\alpha^{[j]}=1\}\) to cover
the base. For instance, rescale the vertex weights to equal one
above a fixed threshold
strictly below \(1/(\dim B+1)\), and zero below a smaller positive
threshold. Their supports have slightly larger neighbourhoods
inside the corresponding stars for the preparations below.
The original annuli used to compare operators may overlap.
Only the smaller disks for altering the maps have to be disjoint.

\smallskip
\noindent\textit{Preparing and varying the principal parts.}
In a \(D\)-holomorphic frame and a target coordinate chart replace
\(\Phi(\zeta,q)\) on a small disk of radius \(r_i\) by its Cauchy
integral from the outer circle. Interpolate with a radial cutoff
equal to one inside \(r_i/2\) and zero outside \(3r_i/4\), and a
parameter cutoff equal to one near the support of \(\alpha_i\).
Only the values of the Cauchy integral on
\(|\zeta|\leq 3r_i/4\) enter the interpolation. After subtraction
of the central value, rescaling to the unit circle gives a change
of order \(O(r_i)\) through two \(q\)-derivatives and a uniform
bound for its first source derivatives. At \(q=0\) the interpolation
fixes any holomorphic label by Cauchy's formula. Write \(\Phi'\)
for the resulting family of maps and \(D'\) for the linearization
of its normalized equation. The inner expression \(H_i(\zeta,q)\)
is jointly holomorphic where the parameter cutoff equals one.
Where that cutoff is zero we retain \(\Phi\).

In general \(\Phi'(z,0)\) differs from \(s(z)\). The variable
\(q\) still belongs to the original bundle, and the factor
\((\partial_q\Phi')^{-1}\) takes tangent vectors at \(\Phi'(z,q)\)
back to that bundle. The inverse exists by the uniform estimate
on the first \(q\)-derivative. The chain rule gives the same
principal symbol for \(D'\) and \(D\).

The perturbation \(D'-D\) is of order zero with coefficients
bounded independently of the preparation radii. Its support
on each fibre has area at most \(C\sum_i r_i^2\). Thus its norm
from \(C^0\) to \(L^4\) is at most \(C'(\sum_i r_i^2)^{1/4}\).
The systems of columns and the original cutoff annuli are now fixed.
Choose the preparation radii small enough to preserve the local
right inverses by the perturbation argument in
Lemma~\ref{lem:node-inverse}.
On the original disks choose \(D'\)-holomorphic frames close to
the original ones by the \(L^4\)-to-\(C^0\) Cauchy--Green estimate
and the Neumann series for the small matrix perturbation.
First change the frames on the original fixed annuli. The change
in a principal-part column is bounded in \(L^4\) by a constant
depending on that annulus times the uniform frame error. Hence
surjectivity persists before any shrinking of cutoffs.

For clarity, let \(P\) and \(\widetilde P\) denote columns in the
old and new cutoffs in \(D'\)-holomorphic frames \(e,\widetilde e\)
on nested disks. Choose the matrix \(U\) with
\(\widetilde e(0)U=e(0)\). For a vector \(B_1\) set
\[
  W(B_1)=\frac{\chi e B_1-\widetilde\chi\widetilde e U B_1}{\zeta}.
\]
In a common \(D'\)-holomorphic frame the numerator is holomorphic
near the centre and vanishes there. Thus the quotient extends
smoothly across the centre. It has compact support in the old
disk and satisfies \(D'W(B_1)=P B_1-\widetilde P U B_1\).
Thus changing the coefficient to \(U B_1\) and adding \(W(B_1)\)
to the section transports a right inverse. Shrink the cutoffs
into the jointly holomorphic disks and fix these radii.
The bounds may now depend on these radii.

Use fixed smooth fibre metrics to measure the \(L^4\) norm of
forms supported away from \(U_0\). A partition of unity on the
parameter space subordinate to the interiors of
\(\{\alpha^{[j]}=1\}\) combines the local inverses into a bounded
right inverse \(Q_0\) for
\[
           L(V,B')=D'V+\sum_i\alpha_i P_i B'_i .
\]
Here \(B'=(B'_i)\) is the vector of principal-part coefficients.
Take the principal-part column \(P_i\) in the frame used for
\(H_i\). This frame is \(D'\)-holomorphic on the inner chart
over the support of \(\alpha_i\).
Extend each weighted column by zero off the support of
\(\alpha_i\). The norm of \(Q_0\) used below controls the supremum of the
section and the Euclidean norm of all its coefficients.

Explicitly, let \(\beta_j\) be the parameter partition, \(I_j\)
the multiplication from the local twist to the untwisted bundle
and \(D'_j\) the local twisted operator. For a common right-hand
side \(f\) zero on \(U_0\), use the local solution
\((V_j,B^{(j)})\) for the lift of \(f\) to the local twist,
extending the coefficient vector by zero in the remaining factors.
On the support of \(\beta_j\), every \(\alpha_i\) in the \(j\)-th
system equals one. Since \(D'I_j=I_jD'_j\) and \(I_j\) is the
exterior identification on all pole charts, we have
\[
 L\left(\sum_j\beta_j I_jV_j,\sum_j\beta_j B^{(j)}\right)
       =\sum_j\beta_j f=f .
\]
The multipliers impose the required vanishing orders. The
primitives for changes of columns are supported off \(U_0\).
On overlaps of patches, pullback in \(L^4\) is used only on
continuous families of forms. Strong continuity follows by smooth
approximation and the uniform Jacobian bounds. Operator norm
continuity was used within a single fixed identification.

Set \(v=aV\) with \(0\leq a\leq\delta\), where \(a\) will vanish
precisely on \(A\). On the inner core use
\[
 G_i\bigl(a\alpha_i/\zeta_i\,;\,
 H_i(\zeta_i,q),\,\partial_qH_i(\zeta_i,0)B'_i\bigr),
\]
interpreting the tangent vector in the target chart at the displayed
base point. Use the sphere family near the zero tangent vector.
Interpolate to \(H_i\) by \(\chi_i\) on the fixed annulus.
For \(q=aV\) the normalized residual there, apart from \(D'v\), is
\(a\alpha_iP_iB'_i+O(a^2)\), also after one derivative in
\((V,B')\) on a fixed small ball. Indeed the only antiholomorphic
derivative at fixed \(q\) is that of the cutoff. The first sphere jet
contributes \((a\alpha_i/\zeta_i)\partial_qH_i(\zeta_i,0)B'_i\)
and the inverse \(q\)-derivative cancels the matrix to first
order. In the core impose \(D'v=0\) and use joint holomorphy.
Invertibility of the \(q\)-derivative on the bubble is unnecessary.

\smallskip
\noindent\textit{Packing and the relative estimate.}
Before inserting the spheres, define the zeroth-order term by
\[
 R'(z,v(z))=(\partial_q\Phi'(z,v(z)))^{-1}
       \bar{\partial}\bigl[\Phi'(z,v(z))\bigr]-D'v(z).
\]

The displayed inverse-derivative formula is used on the exterior
only. In the retained core of an inherited disk set \(D'=\bar{\partial}\)
in its parameter frame and \(R'=0\). No inverse is applied at
large values of the sphere coordinate.

The annular errors from the principal parts are estimated separately.
By linearization, \(R'_q(z,0)=0\), and \(R'(z,0)=0\) over \(A\).
The support in the source lies in a compact regular region away
from the protected marks and nodes. Over \(\operatorname{supp}\alpha_i\)
reserve the entire final closed principal-part disk of index
\(i\), including its core and its cutoff annulus. Reserve also
each inherited core over the closure of its positive-scale locus. Choose
closed neighbourhoods of all these sets in the total family
inside the regions of joint holomorphy, before the corresponding
parameter cutoffs begin to decrease. The residual before insertion
vanishes there. The disks used in the following packing will be
disjoint from these neighbourhoods.

On a regular coordinate disk of radius \((1+\theta)\rho\),
with \(0<\rho\leq\theta\ll1\), write in a \(D'\)-holomorphic frame
\[
 \Phi'(\zeta,q)=m(q)+p(q)\zeta+c(q)\overline{\zeta}+O(|\zeta|^2).
\]
Take \(0\leq\lambda\leq1\). On the core use
\(G(\lambda\rho^2/\zeta\,;\,m(q)+p(q)\zeta,c(q))\), expressing
the tangent vector in the target chart at the indicated point.
Use smooth radial cutoffs constant near their endpoints.
At full scale \(\lambda=1\) interpolate to \(\Phi'\) between radii
\((1-\theta)\rho\) and \((1+\theta)\rho\). To recover \(\Phi'\),
first widen the annulus by decreasing the inner radius to \(\rho/2\),
then decrease \(\lambda\) to zero. Retain the holomorphic core
at zero scale for a nontrivial interval before interpolating from
the holomorphic linear polynomial back to \(\Phi'\).
On a full-scale annulus of
width \(w\) the difference is \(O(w+\rho^2)=O(w)\) since
\(\rho^2/\zeta-\overline{\zeta}=O(w)\). At reduced scale the difference
is \(O(\rho)\) on the widened annulus. On either annulus the
derivative of the cutoff is \(O(1/w)\), and the inserted map
is holomorphic in \(\zeta\) at fixed \(q\). These estimates
hold on a slightly larger complex \(q\)-ball. Cauchy's estimates
show that the interpolated \(q\)-derivative stays close to
\(\partial_q\Phi'\) and has a uniformly bounded inverse. Hence
the normalized residual and its first two \(q\)-derivatives
are bounded independently of \(\rho,\theta\) on the smaller ball.
As long as the expression on the core is holomorphic at fixed
\(q\), impose \(D'v=0\) there. During the final interpolation
at zero scale the residual estimate includes the whole disk.

To estimate the exceptional area on each fibre, fix the
principal parts and a small closed ball of displacements inside
a slightly larger ball on which the coordinate estimates hold.
Enclose the projection of the closed support of \(R'\) over this
ball in a compact regular neighbourhood \(K\) of the total family,
disjoint from the reserved regions. The neighbourhoods chosen above
allow this before any packing. Write \(\pi\) for the projection to
\(B\) and \(K_b\) for the slice at \(b\). Use a smooth vertical
area density on a larger compact regular neighbourhood. Fix a finite
atlas of vertical holomorphic charts with \(D'\)-holomorphic frames.
Take relatively compact subcharts still covering \(K\), shrinking
the displacement ball so that the jets in each subchart range in a
compact subset of a domain of the sphere family in
\cite[Proposition~3.5]{DuGuoXie}. On every packing disk translate
the corresponding coordinate to its centre and retain the frame.
The distance to the chart boundary has a fixed positive lower bound
in these coordinates. Thus the Taylor remainder estimates through
two \(q\)-derivatives, the bounds on the inverse matrices on the
annuli and the comparison constants for the area densities are
uniform before \(\delta,\theta,\rho_*\) are chosen.

\begin{lemma}\label{lem:packing}
For every sufficiently small \(\theta>0\) and every prescribed
upper bound \(0<\rho_*\leq\theta\), there is a finite collection
of coordinate disks \(D\) of radii \(\rho\leq\rho_*\), with
piecewise linear functions \(\omega_D\colon B\to[0,1]\).
At \(\omega_D=0\) the map is unchanged, and at \(\omega_D=1\)
the full-scale interpolation applies. The closed outer disks over
\(\operatorname{supp}\omega_D\) are pairwise disjoint and avoid
the reserved regions. On each fibre the union of the following
sets has area at most \(C\theta\).
\begin{enumerate}
\item the part of \(K_b\) outside the cores with \(\omega_D(b)=1\),
\item the disks with \(0<\omega_D(b)<1\) and the interpolation
annuli of those with \(\omega_D(b)=1\).
\end{enumerate}
The constant is independent of \(\theta,\rho_*\), the number of
disks and the mesh of the parameter subdivision.
\end{lemma}

\begin{proof}
At each parameter take a compact bordered region in the regular
locus with the central slice of \(K\) in its interior. Trivialize
a slightly larger region. All nearby slices lie in the transported
interiors by compactness, also when the central slice is empty.
Choose a finite cover by \(J\) such parameter patches, independent
of \(\theta\), and a subordinate partition of unity \(w_i\).
Let \(F_i=\operatorname{supp}w_i\) and let \(D_i\) be the open
region of the total family on which the \(i\)-th trivialization
is defined. Take a compact regular neighbourhood \(K^+\) with
\[
 K\subset\operatorname{int}K^+\subset K^+
   \subset\bigcap_{i=1}^{J}
   \bigl(D_i\cup\pi^{-1}(B\setminus F_i)\bigr),
\]
contained in the union of the chosen subcharts and disjoint from
the reserved regions. Thus all comparisons on overlapping patches
are made at the same points of the fibre.

On each of the initial reference surfaces take a smooth function
\(h_i\) with values in \((0,1)\) and level sets of area zero,
for instance a rescaled Morse function. Transport it by the
trivialization. Set \(T_i=2\min\{1,Jw_i\}-1/2\). At every
parameter at least one threshold exceeds one. Assign each point
to the first \(i\) for which \(h_i<T_i\), ignoring the level
sets for the moment. Only patches of positive weight enter.

Use a sufficiently fine simplicial subdivision of \(B\).
Within each initial patch take the vertex weights of the fine
subdivision, in a fixed order, on a neighbourhood of \(F_i\).
Choose the mesh so that each closed star meeting \(F_i\) lies
in the initial patch and misses \(\pi(K^+\setminus D_i)\).
This is possible because the latter set is compact and disjoint
from \(F_i\).
Write \(C_{ij}\) for the cumulative sums of these weights,
starting at \(C_{i0}=0\) and ending at one. Use the same height
\(h_i\) in every star of this patch. The assignment to the
\(j\)-th star within patch \(i\) is given by the positive margin
\[
 m_{ij}=\min\bigl\{T_i-h_i,\ h_i-C_{i,j-1},\
 C_{ij}-h_i,\ \min_{k<i}(h_k-T_k)\bigr\}.
\]
Cap the last minimum at \(1/4\), giving it this value for the
empty minimum. For \(w_k\) near zero use the constant \(1/4\)
in the corresponding capped constraint, since \(T_k<-1/4\)
there. This convention is continuous even where the \(k\)-th
trivialization ceases to be available.

Let \(n=\dim B\). At a given parameter at most \(n+1\)
fine weights are positive, so each \(i\) has at most \(n+2\)
distinct cumulative levels. The areas of the strips
\(|h_i-t|\leq5\sigma\) tend uniformly to zero in \(t\) and
the parameter as \(\sigma\) tends to zero. Indeed the height
distribution on the fixed compact reference region has no atoms,
and the transported densities are uniformly bounded. A sequence
of levels contradicting uniformity would have a subsequence
converging to an atom. Choose \(0<\sigma<1/32\) so that on every
fibre the union of the strips about all \(T_i\) and \(C_{ij}\)
on their domains in \(K^+\) has area at most \(\theta\). The
bound \(J(n+3)\) on the number of distinct strips allows this
choice before fixing the fine mesh.

In one initial trivialization transport all slices \(K_b\) over
a closed fine star into one reference fibre of the star. For
small mesh their compact union lies with a uniform margin in
every transported interior of \(K^+\), by compactness and the
finite initial cover. Take a finite disjoint Vitali packing by
closed coordinate disks in these common interiors covering
the union up to area \(\theta\). Indeed arbitrarily small
coordinate disks form a Vitali cover in the fixed smooth charts,
and one takes a finite part of a disjoint cover up to measure
zero. Both the radius bound and oscillation bounds below may
be imposed from the outset.

For a reference disk of radius \(R_d\) use the continuing
holomorphic chart recentered at its transported centre. In the
reference coordinate the resulting change \(F_b\) fixes zero.
Uniform continuity in the vertical \(C^1\) topology on the fixed
charts permits a mesh for which
\(\|dF_b-1\|\leq C\theta\) on every such disk. Integration on
radial segments and injectivity give
\[
 \{|\zeta|\leq(1-C\theta)R_d\}
       \subset F_b(\{|\zeta|\leq R_d\})
       \subset\{|\zeta|\leq(1+C\theta)R_d\}
\]
after increasing \(C\) if necessary. Use the smaller disk as
outer disk, so that \((1+\theta)\rho=(1-C\theta)R_d\).
Uniform bounds on the area densities and their reciprocals give
\(\sum_d R_d^2\leq C'\) for this packing. The loss from the
uncovered set, shrinking and the annuli of inner radius
\((1-\theta)\rho\) is therefore at most
\(C''(\theta+\theta\sum_d R_d^2)\).
Take the reference radii small enough that \(\rho\leq\rho_*\)
and all relevant heights oscillate by less than \(\sigma/4\)
on each transported disk.

For every centre of the packing indexed by \((i,j)\), evaluate
\(m=m_{ij}\) at the moving centre over the whole star where the
weights are defined. No selection is made using its assignment
in the reference fibre.
Extend \(f=\max\{m-\sigma,0\}\) by zero off its domain.
This is continuous. Indeed \(m>\sigma\) forces \(w_i\) to be
bounded away from zero and the fine weight \(C_{ij}-C_{i,j-1}\)
to exceed \(2\sigma\). These conditions keep the support inside
the domain of the centre and of the relevant heights.
On a common further subdivision choose a piecewise linear
function \(g\) with \(\|g-f\|_\infty<\sigma/4\). Define
\(\omega_D=\max\{0,\min\{1,(g-\sigma)/(2\sigma)\}\}\) for the
corresponding disk \(D\). The regions defined by the margins and
the original vertex weights are unchanged by this subdivision.

On \(\operatorname{supp}\omega_D\) one has \(m\geq7\sigma/4\) at
the centre. The whole outer disk then satisfies the strict
inequalities for its pair \((i,j)\). Regions for distinct pairs
are disjoint, and the disks for one pair lie in disjoint transported
disks. If \(0<\omega_D<1\), then \(m<17\sigma/4\) at the centre, so the entire
disk lies in one of the enlarged strips. Conversely, outside
the strips a point of \(K_b\) has an assignment with all its
margins greater than \(5\sigma\). If its assigned packing covers
it after shrinking, the corresponding weight equals one. At most
\(J(n+1)\) packings contribute on the fibre. Adding their losses
to the strip area gives the required bound.
\end{proof}

\smallskip
\noindent\textit{The equation relative to the prescribed fibres.}
Fix the principal-part radii, the operator \(Q_0\) and the finite
charts used in Lemma~\ref{lem:packing}. On each fibre take the
product of the closed ball of radius \(M\leq1\) in the continuous
sections, with matching values at nodes, and the closed ball of
the same radius in the vector variables \(B'\). Use the maximum
norm, so this is a complete metric space. Choose \(M>0\) small
enough for the principal-part charts about the zero vector.
All subsequent constants may depend on these choices.

Let \(r(b)\) be a continuous majorant of
\(\|R'(\cdot,0)\|_\infty\), zero on \(A\). One may take the
maximum on each fibre, since the nonzero values are confined to
a compact regular region, where every point continues locally.
Choose a nonnegative piecewise linear function \(s_0\) with zero
set \(A\), taking \(s_0=1\) when \(A\) is empty. Choose
\(\delta>0\) small and then \(0<\epsilon<1/2\) such that
\(s_0\leq2\epsilon\) implies \(r\leq\delta^2\). Define
\[
 a=\delta\max\{\min(1,\sqrt r/\delta),\min(1,s_0/\epsilon)\}.
\]
Next choose \(\theta^{1/4}\leq\delta^2\) and
\(\rho_*\leq\delta^2\theta\), and apply Lemma~\ref{lem:packing}.
For each disk replace \(\omega_D\) by its minimum with
\(\min\{1,\max\{0,s_0/\epsilon-1\}\}\). Write \(u\) for the resulting
weight. As \(u\) increases from \(0\) to \(1/4\), interpolate from
\(\Phi'\) to the holomorphic linear polynomial on the core of
radius \(\rho/2\), using the widened annulus. Retain the polynomial
for \(1/4\leq u\leq1/2\), with \(\lambda=0\) throughout
\([0,1/2]\). On
\([1/2,3/4]\) increase \(\lambda\) from zero to one with inner
radius \(\rho/2\). On \([3/4,1]\) increase the inner radius to
\((1-\theta)\rho\) at full scale. Use linear parameters on each
interval. Thus \(\mu=\lambda\rho^2>0\) precisely when \(u>1/2\).
All packing weights vanish for \(s_0\leq\epsilon\). In the relative transition
\(\epsilon\leq s_0\leq2\epsilon\) one has \(a=\delta\).
The full area estimate applies for \(s_0\geq2\epsilon\).

Let \(E_b(z,q)\) denote the normalized zeroth-order term after
interpolation and before division by \(a\), with the following
convention on principal-part annuli. It equals \(R'\) on the unchanged region
and vanishes on the holomorphic cores. On the final principal-part annulus of index
\(i\) set \(E_b=0\) only for \(b\in\operatorname{supp}\alpha_i\)
and account for that term separately. Outside this support use
the ordinary prescription, including the region where the
parameter cutoff of the Cauchy preparation decreases.
We claim, uniformly for
\(\|q\|_\infty\leq aM\), that
\[
       \|E_b(\cdot,q)\|_{L^4}\leq C a^2,\qquad
       \|\partial_q E_b(\cdot,q)\|_{L^4}\leq C a .
\]
Here and below the \(L^4\) norms of the residuals are on a fixed
compact regular region in the total family, sliced at \(b\).

If \(s_0\leq\epsilon\), then \(r\leq a^2\), and the estimates
follow from \(\partial_q R'(\cdot,0)=0\) and Taylor expansion.
If \(s_0\geq2\epsilon\), the two terms are uniformly bounded
pointwise and vanish off a set of area at most \(C\theta\)
by Lemma~\ref{lem:packing}. Both norms are then at most
\(C\theta^{1/4}\leq C\delta^2\).

In the relative transition we use a pointwise estimate, since
the interpolation may vary on many disks at once. In the chosen frame,
\(\bar{\partial}_\zeta\Phi'(\zeta,q)=
\partial_q\Phi'(\zeta,q)R'(\zeta,q)\) at fixed \(q\).
Thus the left hand side and its first \(q\)-derivative at zero
are \(O(r)\), as are \(c(0)\) and \(c'(0)\).
On a full-scale annulus of width \(w\) the difference between
the inserted map and \(\Phi'\), together with its first
\(q\)-derivative at zero, is \(O(rw+\rho^2)\).
This follows by subtracting their linear expansions, whose
antiholomorphic terms differ by
\(c(q)(\rho^2/\zeta-\overline{\zeta})\).
On a widened annulus at reduced scale the bound is
\(O(r\rho+\rho^2)\), with \(w\) comparable to \(\rho\).
The latter estimate also applies while removing the linear
polynomial at zero scale. Differentiating the radial cutoff
costs \(O(1/w)\), with \(w\geq\theta\rho\). The derivative of
the unchanged map with respect to \(\bar\zeta\) at fixed \(q\)
contributes \(O(r)\) at zero,
also through one \(q\)-derivative. Multiplying by the uniformly
bounded inverse matrix gives
\[
 |E_b(z,0)|+|\partial_qE_b(z,0)|
       \leq C(r+\rho_*/\theta)\leq 2C\delta^2 .
\]
The bound for \(\partial_q^2 E_b\) on the smaller ball follows
from the uniform residual bound on the larger complex ball and
Cauchy's inequalities. Taylor expansion and the uniform area
bound on the regular region prove the claim in this last case.

Let \(\mathcal{P}_b(V,B')\) denote the error on the principal-part annuli
after subtracting \(a\sum_i\alpha_i P_i B'_i\). By the expansion
on those fixed annuli, the \(L^4\) norm of \(\mathcal{P}_b\) and the operator
norm of its derivative in \((V,B')\) are bounded by \(C a^2\).
For \(a>0\) the equation divided by \(a\) becomes
\[
 L(V,B')+N_b(V,B')=0,\qquad
 N_b(V,B')=\frac{E_b(\cdot,aV)+\mathcal{P}_b(V,B')}{a}.
\]
Set \(N_b=0\) on \(A\), retaining the augmented linear operator
there. All derivatives of \(V\) in the equation occur in \(D'V\),
so \(N_b\) is defined on the entire continuous ball.
Its values vanish near \(\overline{U_0}\). The factor \(a\)
from differentiating \(aV\) gives
\[
 \sup_{\|(V,B')\|\leq M}
 \bigl(\|N_b(V,B')\|_{L^4}
       +\|dN_b(V,B')\|_{C^0\times\mathbb{C}^m\to L^4}\bigr)
       \leq C a ,
\]
where \(m\) is the complex dimension of the coefficient space.
The constant is independent of the fine mesh, the number of
packing disks and their least radius. Consequently we may
choose \(\delta\) at the outset with
\(C\|Q_0\|\delta<\min\{M,1/2\}\). Then \(-Q_0 N_b\) maps the
product ball into itself and is a uniform contraction.

Start the iteration at zero. Each iterate varies continuously
in the parameters by Lemma~\ref{lem:node-inverse} and the
construction of \(Q_0\). The annular cutoffs are smooth and
constant near their endpoints. When a scale goes to zero the
holomorphic expression on the core persists until the zero-scale interpolation
begins. In the core its residual is identically zero. Thus on
the fixed finite collection of charts the undivided residual
coefficients vary continuously in all vertical derivatives.
The estimate \(O(a)\) gives continuity of the divided nonlinear
term at \(A\) in \(L^4\). Uniform geometric convergence yields
a continuous fixed point. It satisfies
\(\|(V,B')\|\leq C\|Q_0\|a\) and hence
\(\|v\|_\infty=O(a^2)\) for \(v=aV\).

Applying the right inverse gives \(W^{1,4}\) regularity on
the bordered pieces and holomorphic extension across the excisions.
For higher vertical derivatives use the undivided equation for
the displacement \(v\), also across \(A\). In regular
charts the coefficients are now fixed smooth functions of the
fibre variable and the unknown, continuous in the parameters in
each vertical smooth norm. Local first-order elliptic estimates
on smaller charts applied to differences first give continuity
in \(W^{1,4}\) from uniform convergence and continuity of the
right hand side in \(L^4\). The embedding into \(C^{0,1/2}\)
and successive interior estimates then give continuity in each
vertical smooth norm. On the retained cores the displacement
is holomorphic. The chain rule on the exterior and joint
holomorphy on the cores prove holomorphy of the final maps.

First perform the Cauchy interpolation. With displacement zero
and the coefficients \(B'_i\) of the solution fixed, increase the
sphere scales as above. Finally use the displacement \(t v\),
\(0\leq t\leq1\). On each packing disk interpolate with the
minimum of the modified weight \(\omega_D\) and a common
nondecreasing piecewise linear function of time from zero to one.
Choose the same piecewise linear parametrization of the three
interpolations for all disks. The closures of the positive-scale
loci are polyhedra after subdivision, since \(a\) vanishes exactly
on \(A\) and the remaining conditions are piecewise linear.
The centres are independent of time. Subtract the corresponding
central sphere on each active disk.

The area estimates at the nodes are uniform throughout this homotopy.
At a new node, for \(|\mu|<\eta^2\), the annulus
\(|\mu|/\eta\leq|\zeta|\leq\eta\) has derivative bounded by
\(C(1+|\mu|/|\zeta|^2)\), hence area \(O(\eta^2)\) by integration.
Off this neck the pieces converge in their two coordinates to the
old disk and the positively oriented sphere. Subtraction gives
flat continuity, also at simultaneous collapses. The derivative
bounds here may depend on the fixed finite packing. They were
not used to choose \(\delta\).

At an original node the homotopy preserves holomorphy in a
neighbourhood of the node. In local target coordinates write the
label as \(c+F(u)+G(v)\) on \(uv=\tau\), as in
Section~\ref{sec:families}. Uniform bounds on two fixed outer
circles give uniform bounds for \(F'\) and \(G'\) on smaller disks
by Cauchy's estimates. The area form of the map is bounded by
\(C(\operatorname{pr}_u^*dA+\operatorname{pr}_v^*dA)\), where
\(dA\) is Euclidean area and the projections are the two
coordinates. Its integral over \(|u|,|v|<\eta\) is at most
\(2\pi C\eta^2\), also on the two axes at \(\tau=0\).
A finite cover of the nodal locus in the family with its time
parameter gives a common bound. The construction is stationary over \(A\).

\smallskip
\noindent\textit{Disks inherited from a face.}
For induction allow an existing disk to carry an expression
\(H(\zeta,w,q)\), jointly holomorphic, with invertible \(q\)-derivative
at \(w=0,q=0\), uniformly invertible for small \(w,q\), and a collar
where \(|\mu/\zeta|\) is that small. Its main label is
\(H(\zeta,\mu/\zeta,0)\) with the indicated subtraction. Require
the expression on a neighbourhood of the closed support of \(\mu\), with \(\mu=0\)
on the inactive side. For the background bundle use the pullback
of \(T_X\) by the auxiliary map obtained by cutting off
\(\mu/\zeta\) near the centre, as in Section~\ref{subsec:sim}.
The matrix \(\partial_qH\) at the cut-off argument and at
\(q=0\) gives a frame there. This uses only small values of the
sphere coordinate. On the core impose the ordinary Dolbeault
equation in this frame and evaluate the solution on the
graph, including its sphere.

For each inherited disk, work on its sheet covering and write
\(\widehat{K}\) for the support of the inherited scale on \(B\).
Inside the given neighbourhood \(W\) carrying the formula choose
closed neighbourhoods
\[
  \widehat{K}\subset\operatorname{int}W_0\subset W_0
      \subset\operatorname{int}W_1\subset W_1\subset\operatorname{int}W .
\]
All interiors are relative to the parameter space. Shrink the
neighbourhoods and reserve concentric subdisks with room for
two annuli in the invertible region. Denote the expression
on the main curve by \(F(\zeta,q)=H(\zeta,\mu/\zeta,q)\),
using \(H(\zeta,0,q)\) when \(\mu=0\). On the inner overlap let
\(T(\zeta)=\partial_q F(\zeta,0)\). Identify a vector \(q\) in
the core frame with \(Tq\) in the exterior tangent bundle.
For the parameter overlap outside \(W_0\) the scale is zero, so
this identification is available on the whole disk. In particular
the gluing maps agree on the intersections of the two kinds of
overlaps. Keep the exterior addition equal to
\(F(\zeta,T^{-1}v)\) on a neighbourhood of the inner overlap.
Its normalized operator there, in the exterior frame, is
\[
                       T\,\bar{\partial}(T^{-1}v).
\]
Indeed \(F\) is holomorphic in the curve variable at fixed \(q\)
on this overlap. Thus the equation there is precisely the core
equation in the other frame. Blend with the usual addition farther
out, averaging the inverses normalized to have derivative one and
then inverting. In the parameter direction make this transition
within \(W_1\setminus W_0\), where the scale vanishes. The two
cutoffs can be combined by their product, leaving the full core
and an annular margin unchanged over a neighbourhood of
\(\widehat{K}\). The enlarged disks are disjoint, so these
constructions descend under the sheet permutations.

Consequently the displacement is holomorphic on the retained
core, including at the centre in the original coordinate.
During displacement use \(H(\zeta,w,tv(\zeta)+q)\), taking the
same expression at \(\zeta=0\) for the sphere to be subtracted.
On the prescribed boundary \(v=0\), so the entire holomorphic
family \(H\) there is unchanged. For a new principal part the first
derivative in \(q\) at \(w=0\) is that of \(H_i\). For a packing disk it is
\(m'(q)+p'(q)\zeta\), invertible on sufficiently small disks.
Uniform smallness of \(v\) on the finitely many compact charts
preserves these bounds on smaller parameter balls.

\subsection{Simultaneous extension from the closed faces}\label{subsec:sim}

\begin{proposition}\label{prop:sim}
Consider a finite diagram as in Definition~\ref{def:replacement},
with any specified holomorphic subdiagram closed under the face
prescriptions. After subdivision, the construction of
Section~\ref{subsec:single} can be carried out in increasing
parameter dimension with the following compatibilities.
\begin{enumerate}
\item On a retained boundary component the main map is the pullback
of the prescribed main map. Each disk of positive scale occurs
on all its inverse sheets with the lifted coordinate and the same
holomorphic expression. These identifications extend over the
closed support of the disk on that face and compose along flags.
\item At a face where a scale vanishes identically, the main
map agrees with the prescribed map. A sphere present in the
limit has the same parametrization as the sphere subtracted
on that sheet.
\item The initial labels are unchanged at the marked jets, and
the entire prescribed subdiagram is stationary. All final main
maps and all final subtracted spheres are holomorphic.
\end{enumerate}
\end{proposition}

\begin{proof}
We argue by induction on the dimension of the parameter simplex.
At a corner we distinguish the closure of the positive-scale locus
from the larger neighbourhood on which the local equation is solved.
Only the closure prescribes lifts of the sphere. Outside this closure
the induction uses only the main label.

Make a barycentric subdivision, using the ordered face
identifications. Index each subdivided generator also by the
sequence of dimensions of the original faces in its flag, using
the same index on paired faces. The vertices of a small simplex
have distinct original face dimensions. Hence each indexed face
generator occurs on at most one face of that simplex, possibly on
several components or sheets. Use the original closed prescriptions when
the stratum changes and identities within a stratum.

Choose the integers \(l\) of the interpolation construction in
decreasing parameter dimension. For an incidence from \(G\) to a
face generator \(G'\), choose \(l(G')\) at least as large as the
maximum total weight on a fibre of \(G\), over all its strata.
Impose this condition simultaneously for all incidences to \(G'\).
On each normalized branch, pullback by a nonconstant holomorphic
map multiplies the vanishing order by its local degree. Thus the
required order is attained even if several source marks coincide.
A contracted branch maps to a marked point, so the displacement
on it is zero. Discarded components remain fixed. In applying
Section~\ref{subsec:single} we retain the marks, the strata and
the branch orders of this initial barycentric subdivision.
Later subdivisions used to describe the supports or to triangulate
a prism introduce no new interpolation conditions.

Let \(N\) be the largest dimension in the diagram. Fix
\(0<t_0<\cdots<t_{N+1}=1\) and keep all maps stationary on
\([0,t_0]\). On each \(n\)-simplex first extend the boundary
homotopies through \(t_n\). On \([t_n,t_{n+1}]\) apply the
single family construction relative to the boundary, which is
stationary from \(t_n\) onwards. Keep the resulting homotopy
stationary after \(t_{n+1}\). On the fixed subdiagram and its
descendants use the stationary homotopy throughout. The choices
in one dimension can be made successively on the same interval.

\smallskip
\noindent\textit{Holomorphic families on the coordinate disks.}
Index a disk by the generator in which it was introduced and its
number there. Call the corresponding parameter face \(\alpha\)
its face of origin. For each pullback include the inverse sheet in the
index. Within this proof write \(s=|\mu|\)
for the size of the scale. Retain the coordinate \(\zeta\) and the whole holomorphic
expression \(H(\zeta,w,q)\) on the closure of \(s>0\). The current
label on a disk has \(q=0\), with the displacement already
incorporated in \(H\). The sphere to be subtracted has label
\(H(0,w,0)\). At \(s=0\) the label on the original disk is
\(H(\zeta,0,0)\), and there is no subtraction on that stratum.
The extension of \(H\) to this locus determines the limiting
sphere from the side \(s>0\).

Arrange that each scale size is nondecreasing in time at a fixed
parameter. For the principal parts increase the scales monotonically.
For the packing disks increase the weight as in
Section~\ref{subsec:single}, so the linear interpolation at zero
scale precedes the increase of \(\lambda\). Keep all scales fixed
during displacement.
The extensions below multiply scales by time-independent nonnegative
functions. The closed supports in space and time are therefore
upward closed in time. We shall choose the centres and coordinates
on their last time slices and restrict them to every earlier slice
of the same support. This convention concerns the domain coordinates
only. In particular the sphere labels can vary during displacement.

A closed support is always the closure of the positive-scale set
in the simplex where the disk is being used, with time included.
The restriction of such a closure need not be the closure of
the restriction. For an index originating on \(\alpha\), denote
its support over \(\beta\supseteq\alpha\) by \(K_\beta\).
For a face \(\rho\subseteq\beta\) our induction requires
\[
 K_\beta\cap(\rho\times I)=
 \begin{cases}
 K_\rho,&\alpha\subseteq\rho,\\
 K_\alpha\cap(\rho\times I),&\alpha\not\subseteq\rho,
 \end{cases}
 \qquad I=[0,1].
\]
The scale is zero in the second case. In the first case the
lifting is along the closed specialization over \(\rho\), even
at parameters on its boundary. Distinct generators may occur on
the same parameter face. We specify the scale and its support
separately for each index of origin and take one copy of the
disk for each inverse sheet.

At every completed step the restrictions of the main labels
agree on the entire disk at a zero of the scale. In particular
on a component discarded at an intermediate face the initial
label is left unchanged. If a specialization contracts under a
retained map, its image is marked and the label there is fixed.
The cutoff used below to extend the main map off the boundary
does not enter the face prescriptions.

We next specify the radii of the disks. For each original
index use a common positive continuous nondecreasing radius \(R(s)\)
on all its copies, measured in the lifted coordinate. Keep a larger
disk, say of radius \(4R(s)\), on which the coordinate and formula
are valid, with the larger disks disjoint and away from the marks.
Initially use a constant radius in the inner core.

Choose a fixed factor \(L\geq64\) at each
passage to a higher dimension. For an index introduced at dimension
\(j\) choose a tolerance \(\eta_*>0\) for the annular inverse
and for the tubular neighbourhood of \(X\) used below. Start with
\(s/R(s)\leq\eta_* L^{j-N}\). At any step, if the present bound
is \(\eta\), replace the retained radius by
\[
 R_{\mathrm{new}}(s)=L^{-1}R(s)
       \bigl(c+(1-c)\min\{s/b,1\}\bigr),\qquad
 0<c\leq1,\quad 0<b\leq\eta cR(0).
\]
For \(s\geq b\) the new bound is \(L\eta\), and for \(s<b\)
this follows from \(R(s)\geq R(0)\). Thus we may reduce the
zero-scale radius arbitrarily at each of finitely many stages
and keep a positive minimum. Apply this one change to all copies
of the index. It restricts an existing expression to a smaller
domain and changes no map, scale, sphere or earlier homotopy.
We use \(R\) again for the reduced radius.

We use this ratio both for invertibility on annuli and for the
tubular neighbourhood below. The fixed factors can be allowed for
at the introduction of the disk, since there are only finitely
many dimensions. For a principal part choose its scale after its
radius, and for a packing disk use \(s\leq\rho^2\) and a core
of radius proportional to \(\rho\). The bounds in \(w\) near
zero and the invertibility margins persist under inheritance.
Indeed, in the lifted coordinate the new expression is the old
one evaluated at \(q+u(\zeta)\). Reserve a smaller closed
\(q\)-ball at introduction and allot a fraction of its margin
to each later stage. The displacements can be made arbitrarily
small by decreasing \(\delta\) in that stage, and the translations
on the zero-scale locus tend to zero as its neighbourhood shrinks.
The bounds on the \(w\)- and \(q\)-derivatives for the annular
and tubular estimates can therefore be taken on the original
compact domains. Derivatives in \(\zeta\) are estimated at each
stage on smaller disks by Cauchy's inequalities. We reduce radii
on all copies before constructing the auxiliary boundary maps.

\smallskip
\noindent\textit{Supports and inverse sheets.}
On a simplex \(\beta\) with barycentric coordinates \(p_i\)
keep the closed support in
\[
 \sum_{i\notin\alpha}p_i
       \leq c_{\dim\beta}\min_{i\in\alpha}p_i,
 \qquad 0<c_0<\cdots<c_N<1.
\]
A scale introduced on \(\alpha\) vanishes on \(\partial\alpha\) by
relativity. In a coface it can be positive only where every
coordinate of \(\alpha\) is positive. Two such regions for
incomparable origins intersect only on the intersection of the
two faces of origin. In fact, for \(i\in\alpha\setminus\alpha'\)
and \(j\in\alpha'\setminus\alpha\) the inequalities give
\(p_i\leq c_{\dim\beta}p_j\) and \(p_j\leq c_{\dim\beta}p_i\).
Both coordinates vanish, and the inequalities then force all
coordinates outside the intersection to vanish. Both scales are
zero there.

For clarity we describe the induction for one index on an
\(n\)-simplex \(\beta\), with \(\alpha\subsetneq\beta\).
The scalar support and the scale are determined by the ordered
parameter faces, independently of the higher generator. Both are
defined even when the number of inverse sheets is zero.
For a generator \(G\) over \(\beta\), let \(e_G\) be the sum of
the degrees of its direct prescriptions on \(\alpha\) to the
specified generator of origin. An empty sum gives \(e_G=0\).
At the origin itself use the identity. If the restriction to a
facet containing \(\alpha\) has terms \(G_j\) with degrees
\(d_j\), compatibility along flags gives
\[
                         e_G=\sum_j d_j e_{G_j}.
\]
On each such facet lift every disk of \(G_j\) by the closed
incidence. The disks avoid all the exceptional values by downward
propagation of marks. On each fibre the restriction of the
incidence map over a slightly larger disk is a proper local
biholomorphism. Its sheets over that disk are trivial. Uniqueness
on overlapping subdisks continues the sheets locally in the
parameters. This gives exactly \(d_j\) inverse disks per disk,
including over the zero-scale edge. The total degree over each
component of the specialized target is \(d_j\), even if its label
is constant or the component is discarded on a smaller face.

Let \(K\) be the union of the closed supports on these facets,
including time. Over their intersections containing \(\alpha\)
the restrictions of the supports are the supports constructed on
the intersection. The coordinates and holomorphic expressions there are the
pullbacks from that face, by induction. The flag rule identifies
their inverse disks, including on closed specializations. More
explicitly, at a point of an intersection choose disjoint regular
coordinate neighbourhoods of the \(e_G\) inverse centres. On each
incident facet the sheets continue uniquely in these neighbourhoods.
The sections agree on every overlap, so the finite closed cover
glues them to local sections, with permutations as transition maps.
This gives a covering of \(K\) with \(e_G\) sheets. Since the
supports are upward closed in time and the centres are independent
of time, this covering is the pullback of its last-slice restriction
under \((p,t)\mapsto(p,1)\). A facet missing a vertex of \(\alpha\)
meets \(K\) only on
\(\partial\alpha\), with zero scale. From that facet only the
current main label at the disk is required. In particular one
does not identify two choices of sphere family by comparing their
values at \(w=0\).

\smallskip
\noindent\textit{Separation before extending the main maps.}
Assume the construction has been made through dimension \(n-1\).
We explain first why the lifted boundary disks of each \(n\)-simplex
are disjoint. We impose the following separation condition at
each step of the induction. In every common higher simplex the
direct inverse disks of two incomparable origins are disjoint
over the intersection of those origins, also at scale zero.
The condition is vacuous in dimension zero. We verify its
preservation below.

Take two disks on facets \(F,F'\) of an \(n\)-simplex and a
parameter in their common domain. For a common index the preceding
gluing identifies the identical sheets and separates the distinct
ones. For distinct indices with the same face of origin, use the
common pullback on \(D=F\cap F'\). On each source piece over
\(D\), disks pulled back from the same generator on \(D\) are
already disjoint by induction. Different source pieces over
\(D\) meet only at excluded nodes. For two origins
\(\alpha\subsetneq\gamma\), where \(F'\) carries \(\gamma\),
the face \(D=F\cap F'\) contains \(\alpha\). Transfer the
\(\alpha\)-disk to \(F'\) using its lift from \(D\). Both disks
can now be compared on \(F'\), even if \(D\) does not contain
\(\gamma\). They are separated there by the previous step and
the full inverse-disk condition. For incomparable origins the
sector inequalities force the parameter to lie on their intersection.
There both disks are direct lifts of zero-scale disks at their
origins, so the separation condition applies. These pairwise checks apply
also at a multiple intersection.

We verify the separation condition for all new origins of dimension
\(n\), before forming any auxiliary map in that dimension.
At a boundary parameter of a new generator, on each normalized
component choose a regular point outside the marks and the old
closed disks. Impose also the following exclusions, simultaneously
for all occurrences of the generator in the finite diagram.

Let \(\alpha,\gamma\) be incomparable origins in any common higher
simplex, with \(\gamma\) the new one. Over
\(\alpha\cap\gamma\) pull each old centre back along the direct
closed specialization to its generator on \(\alpha\).
Project each resulting point to the generator on \(\gamma\)
by each applicable direct closed map. More precisely, map the
two closed specializations into the original higher curve family,
form their fibre product there, restrict the first projection to
the inverse image of the centre graph, and take the image under
the second face map. This is a compact set, since all the
specializations are proper and the centre graphs over their
closed supports are compact. Its fibres are finite. The first
map has finitely many regular inverse centres, the separation
of persistent nodes is finite, and the second map takes a single
value at a point. Contracted images are already marked. This
argument uses the closed maps to the two origins, without
factoring through a possibly discarded component of their
intersection. Only the last time slice is needed since the
centres are independent of time. Exclude these projected points.

A finite union of these sets leaves a regular open region
on each component. Indeed the inherited disks are disjoint
closed coordinate disks with a margin, and the remaining
excluded set in the fibre is finite. A regular point continues
as a section on a small parameter neighbourhood. By compactness
and the local plumbing model, finitely many closed parameter
patches with such centres suffice over the boundary. Near a
nodal fibre the continued points still meet every component,
since smoothing only joins components or adds handles.
Order the new generators arbitrarily. For each generator impose
the same exclusions relative to all preceding generators of the
same dimension, using their finitely many provisional sections.
Two distinct faces of the same dimension are incomparable.
Repeated occurrences of a generator use the same sections.
Distinct generators on the same face correspond to different
pieces as above.

Choose small closed coordinate disks about these sections.
At this step perform all comparisons of inherited disks up to
radius \(16R\), where \(R\) is the reduced radius. Indeed
\(16R\leq R_{\mathrm{old}}/4\) by the choice of \(L\). The
separations required in common higher occurrences hold on the
whole disks after shrinking them and reducing the earlier
zero-scale radii by the rule above. Otherwise a
sequence with radii tending to zero has a limit in a forbidden
centre graph, by properness of the same fibre products.
There are finitely many comparisons, so one reduction of the
radii suffices and increases the bound for \(s/R(s)\) by at most
\(L\). The interiors of the disks are the open sets available
for the principal parts. On patches meeting the boundary choose
the centres and their enlarged disks inside these open sets.
The evaluation argument of Section~\ref{subsec:single} works in
each such open set. Patches away from the boundary need no extra
exclusions. The weights of the packing disks vanish on a
neighbourhood of the boundary. This proves the separation
condition before the new equations are solved and allows us
to fix the boundary radii first.

\smallskip
\noindent\textit{Extension of the main labels.}
For this extension work on the original curves. On every already
constructed side, simultaneously replace the disk expression by
\[
 H\bigl(\zeta,\chi(|\zeta|/R(s))\mu/\zeta,0\bigr),
\]
where \(\chi\) is zero up to \(1/3\) and one from \(2/3\)
onwards, and the middle argument at the centre is zero.
Use the same reduced radii on the boundary and in its collar.
We keep the following property at every step. After cutting off
the sphere coordinate, the auxiliary map varies continuously in
every vertical smooth norm on compact subsets of the regular locus.
At the introduction of a disk this follows from the interpolation
at zero scale in Section~\ref{subsec:single}. To check that the
property survives a later reduction of the radius, compare the
two cutoffs in the same expression \(H\), in local target charts.
Their difference vanishes outside the larger disk. Inside it,
both cut-off sphere coordinates have vertical derivatives of
each order \(j\geq0\) bounded by \(C_j|\mu|\), since the two
radii have positive minima. The same bound holds for the
difference of the resulting maps by the chain rule on smaller
compact charts. This difference therefore extends by zero off
the closed support in every vertical smooth norm. No extension
of \(H\) across the frontier of the support is needed for this
comparison.

To check compatibility at a corner, fix an origin \(\alpha\).
On an intersection containing \(\alpha\), the common regular
disks above identify the full set of inverse sheets. The cutoff
commutes with pullback since the coordinate, scale and radius
agree on each sheet. On a face missing a vertex of \(\alpha\),
the scale is zero wherever the closed support meets that face.
The cutoff then leaves the current main label unchanged.
Finally, the image of a contracted component is marked and lies
outside the disks, so its prescribed constant value is unchanged.
These checks apply to every index since the disks are disjoint.

We verify continuity in the vertical smooth topology under these
pullbacks. For a regular source disk whose centre has regular image,
use continuing coordinates and Cauchy's estimates for the incidence
map. If its centre maps to a target node, a smaller disk maps into
a neighbourhood of the node on which the auxiliary label is
holomorphic. The composite is holomorphic on the source disk,
including on a contracted branch. Uniform convergence on an outer
circle implies convergence in every vertical derivative on smaller
disks. At a source node the values on the two separated branches
agree, since their marked values are fixed. On a smoothing the
Laurent estimates on both outer circles give continuity in the
disk norms of Section~\ref{subsec:disk-interpolation}. The finitely many closed faces thus
give compatible restrictions with the required regularity.

Embed \(X\) in Euclidean space and take a tubular retraction.
Prescribe the initial map throughout the initial stationary
interval, the auxiliary maps on the sides and the original values
on the marks. Subdivide the remaining time so that changes on
the sides and marks in each interval are smaller in each coordinate
than the tube radius divided by twice the square root of the
ambient dimension. Extend these coordinate differences with the
same bounds by the Tietze extension theorem, taking zero on the
initial slice of the interval. Add to the previous map and retract. This gives
a continuous preliminary map. In particular the boundary maps
are fixed before the collar width is chosen.

\smallskip
\noindent\textit{A common collar.}
Take a piecewise linear collar of the boundary of the ordered
\(n\)-simplex, with projection \(r\) and height \(h\), the same
for every generator of this dimension. For example, triangulate
the region between two homothetic simplices as prisms over the
facets in a common vertex order. Then
\(|p_i-r_i|\leq Ch\), with \(r_i=r(p)_i\).
Let \(m(r)=\min_{i\in\alpha}r_i\). Over \((r(p),t)\in K\)
pull back the sheet covering and set
\[
 \widehat{\mu}(p,t)=\mu(r(p),t)\,
       \lambda\bigl(h/(\epsilon m(r))\bigr),
\]
where \(0\leq\lambda\leq1\), \(\lambda(0)=1\), and \(\lambda\)
is continuous, positive below \(1/2\) and zero thereafter.
Use zero at zero denominator and off the indicated set.
Continuity at zero denominator follows from vanishing on
\(\partial\alpha\). The closed support is precisely
\[
             (r(p),t)\in K,\qquad 2h\leq\epsilon m(r).
\]
Indeed at equality with \(m(r)>0\) approximate in \(K\) by active
points and decrease the height. At \(m(r)=0\) use the boundary
itself. The support and the zero set are polyhedral since the
conditions for positivity on the boundary are piecewise linear
inequalities. The sum outside \(\alpha\) is at most
\((c_{n-1}+C(n+1)\epsilon)m(r)\), while the minimum inside
\(\alpha\) is at least \((1-C\epsilon)m(r)\). Thus a sufficiently
small common \(\epsilon\) gives the asserted sector.

If a proper face \(\rho\) contains \(\alpha\), the restriction
at height zero to \(\rho\) is exactly \(K_\rho\). Indeed for
each facet \(F\) carrying the index, \(F\cap\rho\) contains
\(\alpha\), so both \(K_F\) and \(K_\rho\) restrict there to
\(K_{F\cap\rho}\) by induction. At least one such facet contains
\(\rho\). If \(\rho\) misses a vertex of \(\alpha\), the sector
forces every point of the support over \(\rho\) to lie over
\(\alpha\cap\rho\). The restriction just proved for \(\alpha\)
then gives \(K_\alpha\cap(\rho\times I)\), with scale zero.

Continue the disk coordinates on the last time slice over a
slightly larger collar. Here is a local construction. Transport
a slightly enlarged regular disk in a smooth trivialization.
For nearby complex structures solve the Beltrami equation with
its coefficient cut off on an outer annulus. In the central
coordinate the coefficient \(\nu\) tends to zero in every fixed
smooth norm. On the plane add to the identity the Cauchy transform
of the solution of \((1-\nu\mathcal{B})u=\nu\), where
\(\mathcal{B}\) is the Beurling transform. Its unit-modulus Fourier
multiplier gives the Neumann series in a fixed \(L^2\) Sobolev
norm of order greater than two for small \(\nu\). Interior
regularity gives continuous dependence in all vertical derivatives
on smaller disks. These reference coordinates identify the nearby
disks with disks in the plane. In each such identification use
the scalar coordinate prescribed at the projected boundary point.
Average these holomorphic functions with a partition on the
covering of the last time slice, pulled up the collar. The weights
are independent of the curve variable. At height zero every term
is the prescribed function.

We specify the size of the image disk. Write \(R_{\mathrm{old}}\)
and \(R_{\mathrm{new}}\) for the radii before and after the reduction.
At a point of the last time slice let \(s_*\) be its scale size.
Since \(L\geq64\),
\[
 32R_{\mathrm{new}}(s_*)\leq R_{\mathrm{old}}(s_*)/2 .
\]
Use the boundary coordinate as reference on the closed disk of
radius \(32R_{\mathrm{new}}(s_*)\). On nearby copies the average
differs from the identity by less than \(4R_{\mathrm{new}}(s_*)\)
and its derivative differs from one by less than \(1/2\), by
continuity on this compact disk. The line segment estimate gives
injectivity and the argument principle gives an image containing
the disk of radius \(28R_{\mathrm{new}}(s_*)\). Shrink the parameter
patch so that \(16R_{\mathrm{new}}(s)<28R_{\mathrm{new}}(s_*)\)
for the nearby last-slice sizes \(s\). A finite cover now gives a
common collar width.

Make this extension once on the pulled-back covering of a
neighbourhood of the last boundary slice, including the height
direction as below. The construction is independent of sheet
numbering. At earlier times pull back the current boundary
expression \(H\) using the same coordinates and the modified scale.
Monotonicity gives \(R(|\widehat{\mu}|)\leq R(|\mu|)\leq R(s)\)
at each projected point of last-slice size \(s\), where \(R\)
again denotes the reduced radius. Thus the coordinate disks of
radius \(16R\) are available throughout.

\smallskip
\noindent\textit{Extension across the zero-scale locus at \(t_n\).}
Only at time \(t_n\) do we need expressions on a neighbourhood of
the closed support. All boundary labels are then holomorphic.
On the boundary retract a small neighbourhood of the last slice
of \(K\) onto it. This is possible after making it a full
subcomplex by subdivision and normalizing the barycentric weights
of its vertices. Pull back the finite covering and use this
retraction in the coordinate construction just described. Write
\(H_0\) for the retracted expression.
Off that closed slice the scale is zero. Its frontier can meet
the slice only at zero scale, since positivity is relatively open
on the whole boundary. The prescribed boundary label \(f(\zeta)\)
on the inactive side is uniformly close on smaller disks to
\(H_0(\zeta,0,0)\). Indeed the other disks are separated. On a
slightly larger disk continuity of the auxiliary map gives uniform
convergence to the zero-scale label on approaching the frontier,
since the cutoff has no effect at scale zero. Both maps are
holomorphic there. In local target charts Cauchy's estimates give
the same convergence in every vertical derivative on smaller disks.
Solve
\[
                  H_0(\zeta,0,b(\zeta))=f(\zeta)
\]
by the inverse function theorem. The small solution is holomorphic
in \(\zeta\), continuous in the parameters, and tends to zero at
the closed slice. Set \(b=0\) on the slice. The expression
\(H_0(\zeta,w,b(\zeta)+q)\) now extends the entire holomorphic family.
This includes the direction of a facet missing a vertex of the
origin.

Let \(K_*=\{p\in\partial\beta:(p,1)\in K\}\). By monotonicity
and stationarity of the boundary scales from \(t_n\) onwards,
\(K\cap(\partial\beta\times[t_n,1])=K_*\times[t_n,1]\).
Indeed every positive scale on the boundary remains positive at
\(t_n\) if it was positive earlier, and is constant thereafter.
Taking closures gives the asserted equality. Choose a small closed
neighbourhood \(U_*\) of \(K_*\) in the boundary on which the
retraction just used is defined.
Choose \(\eta_0>0\). In the collar take
\[
 W=\{p:r(p)\in U_*,\quad
          0\leq h(p)\leq\epsilon m(r(p))/2+\eta_0\}.
\]
It contains the new closed support at \(t_n\) in its relative
interior, even when \(m(r)=0\). Merely multiplying the collar
height by a constant would give no margin at that corner.
For \(r\in K_*\) keep the expression pulled from \(r\) also
where the collar cutoff vanishes, with zero scale there. For \(r\notin K_*\)
use the translated expression at zero scale. At earlier times
only the closed support is subject to the disk prescription.

Shrink all \(U_*\), the heights \(\epsilon\) and the extra
widths \(\eta_0\) together. The enlarged disks on these
neighbourhoods are disjoint, avoid the marked sets and leave
the reserved disks available. Indeed, otherwise a sequence of
intersections has a limit on the boundary, in the intersection of
the corresponding closed supports. Pass to local sheets there.
Distinct sheets stay distinct in an evenly covered neighbourhood.
The modified radius is bounded by the radius at the projected
point on the last time slice, and the same is true in the limit
from the inactive side, where the radius is \(R(0)\).
This contradicts the separation on the boundary. The argument
also applies with a reserved disk or a mark in place of one
sheet. Take a single \(\epsilon\) below all resulting bounds
for this dimension. Each \(W\) is used only for the present
extension. It is not propagated to the next dimension.

\smallskip
\noindent\textit{Imposing the local formulas.}
On the collar disks prescribe the auxiliary expression with the
modified scale, including the zero-scale extension on \(W\) at \(t_n\).
These prescriptions are close to the preliminary map in a
sufficiently thin collar. More precisely, for a
transported disk of scale \(s\) and its modified scale
\(s'=\lambda s\), both measured in absolute value, the error is at most
\[
 C\left(\frac{s}{R(s)}+\frac{s'}{R(s')}\right)+o(1).
\]
The two fractions bound the respective changes from the value at
\(w=0\). The error tending to zero comes from continuity in the
transported charts and the small translation on the zero-scale locus.
At the introduction of the index choose the tolerance in the
radius estimate so that the first term is less than one eighth
of the tube radius. Shrink the collar and \(W\) so that
the total is less than one quarter. This only decreases upper
bounds on the common width. Within the coordinate disks of radius
\(16R\) prescribe the auxiliary expressions up to radius \(12R\).
Prescribe them on \(K_\beta\cap(\beta\times[0,t_n])\) and on
\(W\times\{t_n\}\). These closed prescriptions agree on their
intersection.

Near the marks express the differences from the initial label by
the holomorphic inverse additions. They are small on a uniform
neighbourhood by compactness, since they vanish on the marks.
Prescribe the zero difference throughout the initial stationary
interval. These differences and those prescribed on the sides
satisfy the required branch orders. Apply the relative disk extension
with time included in the parameter. Continuity in the disk norms follows from uniform
convergence on the outer circles and the Laurent estimates.
Average the vector extensions in the pullback of \(T_X\) with
parameter-only weights and invert the addition on smaller
neighbourhoods. The resulting germs have the prescribed orders
and exactly the required side and bottom values. Both these germs
and the preliminary map agree with the initial label on the
compact marked set. Shrink the protected neighbourhoods so that
their distance there is less than one quarter of the tube radius.

On the remaining compact regular region approximate vertically by
smooth maps, keeping the disk prescriptions through radius
\(10R\), the germs, the initial stationary interval and the sides.
Here is the local extension argument. Near a required point with
\(\lvert\zeta\rvert\leq10R\), use the extended disk coordinate
\(\zeta\) in a regular product chart. The radius \(R\) is continuous
and bounded away from zero on the compact set under consideration.
Choose two nested fixed vertical disks about the point. After
shrinking the parameter chart, the larger closed disk lies in
\(\lvert\zeta\rvert<12R\) at every nearby parameter where the
prescription applies. Work on this fixed disk. The prescribed
parameter set is the union, within the chart, of the closed support
through \(t_n\), \(W\) at \(t_n\), the sides and the initial
stationary interval. Omit any pieces missing the chart. The maps
agree on the larger disk wherever two prescriptions apply.
The same construction works for the protected germs after shrinking
their domains. The Euclidean-valued maps on the resulting closed
parameter set vary continuously in every vertical smooth norm. Extend off
this parameter set by a locally finite partition on its complement
using values at nearby points of the set, with distances tending
to zero there. Shrinking the neighbourhoods gives the required
closeness to the preliminary map. In charts missing the prescriptions
use vertical convolution. Average by fibre-smooth partitions on the
smaller charts, using only charts respecting the given maps at prescribed
points. This also applies on the annuli about protected node charts.
Retract in the tube and leave the holomorphic inner regions unchanged.

Restore the full graph formulas in the cores, with their
subtracted spheres. On the common outer annuli the cutoff equals
one, so no change of the exterior map is necessary. A zero of the
scale is handled by the graph and its subtraction, as in
Section~\ref{subsec:single}. At \(t_n\) the boundary labels
are holomorphic, and the inherited expressions have a neighbourhood
of the form required there. Keep the parameter frame through
\(5R\), use the inner overlap between \(5R\) and \(7R\) and blend
the inverse additions between \(7R\) and \(9R\). All these annuli
lie where the cutoff is one and the frame change is invertible.
Solve relative to the whole boundary, taking the new principal
parts in the reserved regions near it. The holomorphic core
therefore retains the full translated expression through \(4R\)
on the closed support and a neighbourhood of it. On overlaps the
expressions agree in the lifted coordinates. All later
displacement is zero on the boundary.
In particular it preserves the full expressions on faces carrying
the index, including their zero-scale points. On a face missing
the index it preserves the main label. All corrected germs still
have the required vanishing orders.

This completes the induction. In dimension zero there are no
inherited disks and the construction starts with the single family
case. In the step just proved the order of the choices was boundary
coverings, disks for the principal parts and common radii, auxiliary side maps,
preliminary extensions, a common collar with the neighbourhoods \(W\), and finally
the new equations. The only changes to a previously completed
simplex were restrictions of domains on which a holomorphic
formula had been retained. No previously constructed homotopy
was altered.
\end{proof}

\subsection{The signed prism}

\begin{theorem}\label{thm:replacement}
For every smooth projective rationally connected complex variety
of positive dimension and every integer \(s\geq0\), the relative
replacement property \(\mathcal{R}_s(X)\) holds.
\end{theorem}

\begin{proof}
Apply Proposition~\ref{prop:sim} to the diagram. Represent both
the subtracted spheres and the positive spheres separated at a node
by product families with fibre \(\mathbb P^1\). Within this finite
diagram choose one fresh index for each distinct parametrized
sphere map on a given ordered simplex. On each face use the index
chosen for the restricted map and the identity on the sphere
coordinate, even for a constant map. Thus equal auxiliary terms
cancel with all their face prescriptions. As in
Section~\ref{subsec:marks}, subsequent postcomposition preserves
the chosen indices.
Choose a compatible triangulation at the top and identify it with
the triangulation at the bottom. Retain the indices and prescriptions
on the fixed subdiagram. Triangulate the prisms relative to these
ends, compatibly with the original faces, the closed supports and
the zero sets of the scales. The stationary interval at the bottom
misses all closed supports. Trivialize the finite coverings on the
required closed simplices. For a simplex \(\sigma\) let \(I_\sigma\)
index the disks active on its relative interior, counting inverse
sheets separately. Over the closed simplex use the main family
with graphs inserted precisely for \(i\in I_\sigma\).
For such a disk use
\[
      \zeta W_1=\mu W_0,\qquad w=W_1/W_0 ,
\]
glued to the exterior by projection on the outer annulus. Label it
by \(H(\zeta,w,0)\) and subtract an independent sphere labelled by
\(H(0,w,0)\). At zero scale the graph consists of the main disk and
a sphere meeting at a node. The neck estimate above and the
holomorphic estimates at old nodes give the required regularity.
Over the open simplex the main curve and each negative sphere are
smooth and connected, taking each connected piece separately after
any prescribed partial normalization.

Consider one retained incidence of degree \(e\) on a face and a
target disk whose scale is positive on the relative interior.
Its full inverse image consists of \(e\) regular disks, since the
target disk avoids all critical, nodal and contracted images.
Positivity is open, so every one of these disks is present on
each incident higher simplex for this incidence. The old map off
the disks and the identity in the lifted graph coordinates agree
on the gluing annuli. At a subsequent zero of the scale, the two
branches agree at the attaching point. Over the new target sphere
there is one sphere of degree one on each of the \(e\) sheets,
and the degrees over the old components are unchanged.

If the scale vanishes identically on the face, separate the new
persistent node. Retain the original prescription on the main
piece. The separated sphere and the subtracted sphere represent
the same product generator, with degree one and the identity
on the sphere at every further restriction. This applies also
when the main component to which the sphere was attached is discarded.

To check an arbitrary flag for one disk, follow its lifted sheet
until the first face on which the scale is identically zero.
Before this face the sheet identifications compose by the closed
flag rule. At this face the sphere is separated, and afterwards
only its identity restrictions occur. Its final generator therefore
agrees with that for direct separation on the last face. A main piece
already discarded on a face carries no active disk there. Any
sphere separated from it on that face has its own prescription.
The whole specialization of the discarded main piece remains
discarded. The verification applies independently to simultaneous
collapses because the disks are disjoint. Away from the disks the
original prescriptions apply. The closed incidence condition gives
finitely many new marks from the node images. Taking their union
over repeated occurrences does not change the generators or the
vanishing orders used in the original deformation.

Write \(C_\sigma\) for the resulting main chain minus the
independent spheres on \(\sigma\), and \(\partial_\tau\) for the
unsigned restriction to a facet \(\tau\). First suppose the original stratum
is unchanged. After identifying the disks active on \(\tau\) with
their continuations in \(\sigma\), we have
\[
 \partial_\tau C_\sigma
   =C_\tau+\sum_{i\in I_\sigma\setminus I_\tau}
                 \bigl([S_{i,\tau}]-[S_{i,\tau}]\bigr)=C_\tau .
\]
Here \(S_{i,\tau}\) is the restricted sphere with its entire system
of face prescriptions. Its first occurrence is separated from the
main curve and its second comes from the independent subtraction.
Thus two adjacent simplices give the same chain on their common
facet even when their lists of active disks differ.

If the stratum changes, let \(G_j\) be the retained terms of the
old prescription with degrees \(e_j\). After the same cancellations
on each sheet, \(\partial_\tau C_\sigma=\sum_j e_j C_{\tau,j}\),
where \(C_{\tau,j}\) is the chain constructed on \(G_j\) over
\(\tau\). Indeed each active disk of \(G_j\) has exactly \(e_j\)
lifts for that occurrence. Discarded main components give no term.
Orient the prism by time first. Interior facets now cancel with
opposite orientations, and lateral facets give precisely the
prescribed lower prisms. The bottom is the subdivision \(S\)
and the top gives a chain map \(Q\) with holomorphic labels.
Thus \(\partial P+P\partial=Q-S\). On the fixed subdiagram
\(Q=S\) and the entire prism is holomorphic.
\end{proof}

\subsection{Fillings with prescribed boundary}
A holomorphic boundary may move during the preliminary deformation
of Lemma~\ref{lem:preparation}. We first subtract the prism swept
out by the boundary. This restores the original boundary without
increasing the dimension of the filling.

\begin{corollary}\label{cor:relative}
If \(\mathcal{R}_s(X)\) holds, then
\(H_r(E_\bullet(X)/E_\bullet^{\mathrm{hol}}(X))=0\) for
\(0\leq r\leq s\). Consequently the inclusion induces a
surjection through degree \(s\) and an injection through degree
\(s-1\). For surjectivity through degree \(s\) it suffices to
assume \(\mathcal{R}_s^{\mathrm{abs}}(X)\).
\end{corollary}

\begin{proof}
Fix \(0\leq r\leq s\). Let \(c\in E_r(X)\) represent
a relative cycle, and let \(z=\partial c\in E_{r-1}^{\mathrm{hol}}(X)\),
taking \(z=0\) if \(r=0\). Choose marks on the whole diagram of
\(c,z\) and their descendants. Apply Lemma~\ref{lem:preparation}
with consistent indices for the prism \(D\) and its upper end
\(h\), using identical generators on cancelling faces and all
their subfaces. Retain the original generators at the lower end.
The prism \(D(z)\) need only be holomorphic near the marks. Define
\[
 c'=h(c)-D(z)=c+\partial D(c).
\]
Since \(\partial z=0\), the prism formula gives \(\partial c'=z\).
The common end \(h(z)\) in \(h(c)\) and \(D(z)\) cancels with
its full prescriptions. Incidences in the prism are restrictions
of old ones or identities, so the original marks suffice. Prescribe
only \(z\) and its descendants at the lower end. All these choices
are made before applying the chain identity.

The chain \(c'\) still has parameter dimension \(r\). Apply
\(\mathcal{R}_s(X)\) with \(z\) and its descendants
fixed. It gives
\[
 S(c')=Q(c')-\partial P(c')-P(z).
\]
Here \(Q\) is a chain map and \(P(z)\) is a holomorphic cycle
because the prescribed subdiagram is fixed and \(Q(z)=S(z)\).
Let \(R\) be the subdivision prism with
\(S-\operatorname{id}=\partial R+R\partial\). It preserves the
holomorphic subcomplex. In particular we obtain a holomorphic filling
of the original boundary,
\[
 \partial\bigl(Q(c')-R(z)\bigr)=Q(z)-S(z)+z=z .
\]
To compare the chains themselves we must keep \(P(z)\). In the
original complex the two prism identities give
\[
 c=Q(c')-P(z)-R(z)-\partial\bigl(P(c')+R(c')+D(c)\bigr).
\]
The first three terms are holomorphic, proving relative vanishing.
The long exact sequence gives the assertions about inclusion.
For absolute cycles take \(z=0\) and \(c'=h(c)\). The last identity
then uses only \(\mathcal{R}_s^{\mathrm{abs}}(X)\).
\end{proof}

\section{Excision and the trace of a family}\label{sec:trace}

In the direct limit defining \(T_\bullet(M)\) in
Section~\ref{sec:families}, each finite chain is taken in a single
compact smooth domain. Such domains are cofinal among compact
subsets by a smooth exhaustion and the regular value theorem.
For the group of integral cycles with the flat norm of
\cite[Definition~2.2 and (2.7.1)]{LimaFilhoCycleMap},
\cite[Theorems~2.4 and~2.5]{LimaFilhoCycleMap} give natural isomorphisms
\[
 H_r(T_\bullet(M))\simeq H_{r+2}(M,\mathbb{Z}),\qquad r\geq 0.
\]
Indeed a compact smooth domain is a Lipschitz neighbourhood retract,
as one sees by embedding its double, projecting onto the double and
retracting a boundary collar. The original and induced Riemannian
metrics are uniformly equivalent on a compact domain, so they
define equivalent mass and flat norms there. The isomorphisms
commute with inclusions of domains and with smooth maps on compact subsets. Filtered direct
limits are exact. We use the same letter \(t\) for the trace on chains
and for the resulting homomorphism to singular homology.

\begin{theorem}\label{thm:trace}
Suppose that \(\mathcal{R}_s^{\mathrm{abs}}(\mathbb{P}^1)\) holds.
For every simply connected smooth manifold \(M\) of finite CW type
the trace induces isomorphisms
\[
 t_*\colon H_r(E_\bullet(M))\xrightarrow{\ \simeq\ } H_{r+2}(M,\mathbb{Z})
 \qquad (0\leq r\leq s).
\]
\end{theorem}

The assumption enters only in the initial calculation for the
two-sphere. The excision argument does not involve holomorphic
replacement.

\subsection{Cutting a finite collection of families}

\begin{lemma}\label{lem:trace-excision}
Suppose \(M=U\cup V\), where \(U,V\) are open and \(U\cap V\)
is nonempty and simply connected. Then
\[
 E_\bullet(U)+E_\bullet(V)\longrightarrow E_\bullet(M)
\]
is a quasi-isomorphism.
\end{lemma}

\begin{proof}
Fix a finite chain and take the finite diagram of all its generators
and their iterated faces. Identify corresponding ordered parameter
faces as in Section~\ref{subsec:marks}, including every term of
each face restriction. Denote the resulting polyhedron by \(P\).
We work on the separate occurrences of the original closed simplices
and use functions on \(P\) for choices shared by all occurrences.
Write \(f\) for a label on a total space and choose a smooth function
\(u\colon M\longrightarrow[0,1]\) equal to zero outside \(V\) and one
outside \(U\). Write \(H=u\circ f\).

\smallskip
\noindent\textit{Compatible regular bands.}
Fix \(p\in P\). Shrink a star of \(p\) to avoid closed cells
missing \(p\) and to separate the neighbourhoods of its distinct
preimages in each original simplex. For each such occurrence,
consider the unique face containing it in its relative interior.
After normalization each component of the fibre is either discarded
or maps by the direct prescription to a smooth curve of a generator
on that face. On the interior of the original simplex this map is
the identity. Exclude the marked values,
the images of nodes and contracted branches, and the critical values
of the coverings. Propagate these exclusions down the face maps of
the finite diagram. On a retained branch exclude also the inverse
images of these exceptional points for this choice of \(p\). There
are only finitely many excluded points on each noncontracted sheet.
Whole discarded or contracted components contribute only finitely many
values of \(H\) in the fibres over \(p\).

We first verify that the collection of inverse disks required for
a single coordinate is finite. For each retained component \(C\)
at an occurrence of \(p\), write \(\pi_C\colon C\to Y_C\) for the
direct map just described, keeping the index of the target generator.
For a noncontracted incidence \(h\colon C\to C'\) on these branches,
compatibility along flags gives \(Y_C=Y_{C'}\) and
\(\pi_C=\pi_{C'}\circ h\). Thus passage along an incidence in
either direction preserves the pair \((Y_C,\pi_C(x))\) at a
regular point \(x\). For a sufficiently small disk in a fixed
target \(Y\) avoiding the exceptional values, all required disks
are among its inverse disks under the maps with \(Y_C=Y\).
Their number, counted with occurrences, is bounded by
\(\sum_{Y_C=Y}\deg\pi_C\). Identifying parameters does not
identify distinct target generators.

Pull back a coordinate of the target disk to all these inverse
disks. After shrinking the parameter neighbourhood, the regular
disk condition and properness exclude additional inverse sheets
for each of the finitely many closed incidences.
Proceed up the faces in order of increasing dimension. In a continuing
coordinate on a higher disk the desired changes of coordinate have
already been specified on the incident boundary faces. They coincide
on intersections by composition of the incidence maps. Normalize the
continuing coordinate so the change at the centre parameter is the
identity. Extend the changes into the parameter simplex by a local
retraction onto the union of the incident boundary faces. In
barycentric coordinates one can subtract the minimum of the
coordinates transverse to the central face from each of those
coordinates and renormalize the sum to one. The extended changes
are holomorphic and uniformly close to the identity in \(C^1\) on
a smaller disk. They are injective there by the line segment estimate,
and their images contain a common smaller disk by the argument
principle. This constructs the required coordinates, with continuous
vertical derivatives. At a repeated occurrence the prescribed
coordinate is used only once. Changes of sheet numbering permute the
entire collection. By closedness of the marks and properness, smaller closed
disks avoid the excluded loci throughout a smaller neighbourhood.

These disk systems admit compatible cutoffs. Multiply a smooth bump
of the common coordinate by a parameter cutoff supported inside the
chosen neighbourhood and use the same product on every copy, zero
elsewhere. The full inverse-sheet condition makes these functions
agree under pullback. The construction also works over several
occurrences of a parameter face by using the common parameter cutoff.

Choose \(r\in(1/3,2/3)\) avoiding all exceptional heights over \(p\)
and regular for the restrictions of \(H\) to the smooth pieces there.
This is possible by Sard's theorem. The level is a finite disjoint
union of circles, possibly empty. In the lowest families at \(p\)
use the flow of a vector field \(\xi\) with \(dH(\xi)=1\) to identify
a small band about each circle with a product. Choose an angular
coordinate with the product orientation. Pull this coordinate back
to every inverse circle, retaining the index of the original circle.
Over a neighbourhood of \(p\) we obtain maps
\[
 (H,\Theta)\colon \{|H-r|<\eta\}\longrightarrow
 (r-\eta,r+\eta)\times S^1
\]
which on each annulus are orientation-preserving finite coverings,
compatible with every incidence. To construct \(\Theta\), cover the
central closed bands by finitely many of the disk systems just
described. Continue the central angular function in each coordinate,
viewing it as complex-valued. Average with the compatible cutoffs
divided by their sum and normalize to absolute value one. On the
central bands the extensions agree. Compactness and vertical \(C^1\)
continuity ensure that the average is nonzero and the product
Jacobian is positive on smaller bands. Bands over distinct original
circles remain disjoint. Properness excludes additional points of the smaller bands.
The resulting local diffeomorphisms are proper over compact substrips,
hence are coverings. Over a finite collection of small rectangles
covering a closed substrip the local inverse maps continue by the
inverse function theorem. Their transition permutations are locally
constant. This also proves local constancy of the circle degrees
through a degeneration elsewhere on the curve.

For each original circle let \(\gamma\colon S^1\longrightarrow U\cap V\)
be its label in the chosen angle. Shrink the parameter neighbourhood
and the band so that \(f\) and \(\gamma(\Theta)\) are joined by unique
short geodesics in \(U\cap V\). This is possible on every lift because
the labels agree on the central circle. Choose a smooth contraction
of \(\gamma\) in \(U\cap V\), constant in time near its two ends,
using simple connectivity and relative smooth approximation.

\smallskip
\noindent\textit{Simultaneous choices and surgery.}
Take finitely many such neighbourhoods covering \(P\), with smaller
closed sets still covering it. The central levels may be moved a
little inside the bands without changing the preceding choices of
angles or contractions. Choose distinct levels \(r_j\) in
\((1/3,2/3)\) and restrict to bands with disjoint closed height
intervals. Choose piecewise linear functions
\(\lambda_j\colon P\longrightarrow[0,1]\) supported inside the corresponding
neighbourhoods whose sets \(\{\lambda_j=1\}\) cover \(P\).
For example assign each simplex of a sufficiently fine subdivision to
one of the neighbourhoods containing it, and take a further subdivision
so the closed stars of the assigned subcomplexes remain in the
respective neighbourhoods. Use value one on these subcomplexes and
zero at the other vertices. All plateaux can be made subcomplexes
simultaneously. The disjoint height intervals ensure that none of
the following surgeries interferes with another.

For \(v\in[0,1]\) and parameter \(p'\), let
\(a=v\lambda_j(p')\). As \(a\) increases, first deform \(f\)
to \(\gamma(\Theta)\) near the middle of
the band by the short geodesics, and then contract this loop to its
chosen point on a smaller band. Use smooth cutoffs in the original
height, with the first cutoff one on the support of the second.
On the resulting constant region deform the complex structure to
the cylindrical structure on a still smaller band. More precisely, let
\(s=H-r_j\), write \(\Theta=\exp(\sqrt{-1}\theta)\) locally, and pull
back the metric \(ds^2+d\theta^2\) and its oriented area form
\(\omega\). For the old complex structure \(J\), interpolate by convex
combinations from \(\omega(-,J-)\) to the product metric, with a
cutoff in \(s\), and take the associated oriented conformal structures.
This operation commutes with the maps of sheets, which were
holomorphic and preserve \(s,\Theta\).

For regular holomorphic coordinates use the local Beltrami
construction in Section~\ref{subsec:sim}. In a common disk first
make an orientation-preserving real linear change that makes
the coefficient vanish at the central point. On rescaling a
smaller disk and shrinking the parameter neighbourhood, the
cut-off coefficient becomes arbitrarily small in any fixed smooth
norm. The same Neumann series and interior estimates give continuity
in all vertical derivatives. The common linear normalization and
cutoff give identical Beltrami coefficients in the lifted coordinates
on each incidence. The resulting local solutions therefore agree
on all inverse sheets.

Finally cut the middle circle and insert a cylinder of length \(L\),
with constant label, using the product structure on \(|s|<2c\)
for some \(c>0\). Increase \(L\) continuously from zero to infinity
on the last subinterval of the deformation, reaching infinity precisely at
\(a=1\). On a connected annulus of degree \(e\) over the common
cylinder write \(\Theta=\exp(\sqrt{-1}e\varphi)\), with \(\varphi\)
of period \(2\pi\), and let \(x\) run from \(-c\) to \(L+c\).
The complex coordinate on the universal cover is
\(x/e+\sqrt{-1}\varphi\). The end coordinates
\[
 z=\exp(-(x+c)/e-\sqrt{-1}\varphi),\qquad
 w=\exp((x-L-c)/e+\sqrt{-1}\varphi)
\]
satisfy \(zw=\exp(-(L+2c)/e)\). At infinite length the parameter
is zero, giving the two disks joined at their centres. The end
attachments are independent of \(L\) in their respective product
coordinates. At finite length one obtains smooth trivializations
by stretching the interval with translations near the ends.

If an incidence has annular degree \(h\), write \(e=he'\) for the
two degrees over the common cylinder. The angles satisfy
\(\varphi'=h\varphi+\beta\) with \(\exp(\sqrt{-1}e'\beta)=1\).
The two maps are
\[
 z'=\exp(-\sqrt{-1}\beta)z^h,\qquad
 w'=\exp(\sqrt{-1}\beta)w^h .
\]
The target plumbing parameter is the \(h\)-th power of the
source parameter. Changing the local angular lifts by
\(\delta,\delta'\), with \(e\delta,e'\delta'\in2\pi\mathbb{Z}\),
rotates the two source coordinates by opposite angles
\(-\delta,\delta\) and replaces \(\beta\) by
\(\beta+\delta'-h\delta\). Thus the maps are independent of these
choices. Under composition the angles give
\(h_2\beta_1+\beta_2\) for successive degrees \(h_1,h_2\).
The maps therefore extend through the new nodes and compose on
the separated branches without a global choice of angular lifts.

\smallskip
\noindent\textit{The resulting chains.}
All closed face maps extend over the surgery. Off the bands they are
the original maps. On the bands they are the maps of cylinders just
constructed, which agree with the original maps in the attaching
coordinates. The bands avoid old marks, contracted components and
nodes, including on the special fibres. The new marked points are the
cap centres on the two branches. They form finite continuous multisets
on each stratum by the local description of the circle coverings, and
their images are cap centres. Away from the centres the maps of strips
are unramified, with all inverse disks present. At a new node,
the power formulas show that points tending down the neck map down
the corresponding neck. Old necks are unchanged in a neighbourhood
and new necks have constant label. Thus the regularity and neck-area
conditions still hold.

Triangulate the upper ends compatibly with the plateaux, retain the
initial triangulations on the lower ends and triangulate the prisms
by coning their already triangulated boundaries inductively. Use common
orders on identified faces. The relative interior of each new simplex
projects into a single old open face, since a nonnegative affine
barycentric coordinate either vanishes identically or is positive
there. On that face use the original prescribed families with their
multiplicities. Separate precisely the new nodes persistent on the
open simplex and take the connected pieces as generators. The
separations extend over its closure by the end coordinates. The set
of connected pieces after those separations is locally constant over
the closed simplex, since smoothing any of the remaining nodes
preserves the connected components of the nodal curve. Thus these
pieces can be followed over the whole simplex. Each is smooth over
its interior. Index each piece by the original target generator,
the ordered simplex in its prism and the connected piece after
separation. Use this same index for every occurrence, independently
of the flag and of the inverse sheet. At the bottom retain the
original indices.

On a face separate the additional persistent nodes. Consider
one incidence of Section~\ref{subsec:incidence} of degree \(e\)
over the open face. For each target band with \(a=1\), its
full inverse image consists of source bands with \(a=1\),
disjoint from the nodes and contracted components. Only these
bands separate into capped halves. Bands with \(a<1\) remain
uncut or contain finite cylinders. The power maps therefore
carry each resulting source piece to a single target piece.
Every piece contains an open set of the old normalization, since
each inserted half-cylinder is attached along an old annular collar.
On the source we may take this open set away from the finitely many
ramification points of the old map. The map on each piece is thus
nonconstant. Retain it even when the new label is constant.

Fix a target piece \(B\) and denote by \(A_i\) the pieces above
it. If \(d_i=\deg(A_i\longrightarrow B)\), then
\[
                         \sum_i d_i=e .
\]
To see this, take a regular disk in the part of \(B\) inherited
from the old normalization, away from the cuts. Its \(e\) inverse
disks are partitioned by the \(A_i\), with \(d_i\) disks in each.
We verify that the degree of the closed incidence from \(A_i\)
to \(B\) remains \(d_i\). The old maps off the strips and the power maps on them
give its continuous extension. On each component of a specialized
\(B\) choose a smooth value away from cap centres, nodes, critical
values and contracted images. The inverse disks persist by the
argument principle and exhaust the inverse image by properness.
Thus each such component receives total degree \(d_i\) from the
specialization of \(A_i\).

To check a flag, write \(h_i\colon A_i\longrightarrow B\) for
this closed map on a face and let \(F\) be a smaller face. For
a noncontracted piece \(A'\) after further separation the maps fit
into a commutative square
\[
 \begin{array}{ccc}
 A'&\xrightarrow{\ h'\ }&B'\\
 {\scriptstyle \nu_A}\downarrow&&\downarrow{\scriptstyle \nu_B}\\
 A_i|_F&\xrightarrow{\ h_i|_F\ }&B|_F .
 \end{array}
\]
The vertical maps identify the separated branches. To determine
\(B'\), take a regular patch of \(A'\) away from the cuts and the
old nodes whose image misses the nodes. The old flag rule fixes
the target branch there. The full inverse circles were cut, so
continuation on the connected piece cannot cross to another target
piece. This determines \(B'\) and \(h'\) off the caps. On the caps
the power formulas commute with separation and compose, and at
old nodes the old closed prescriptions apply. The two sets of
charts are disjoint. Equality extends by continuity to the closed
specialization, including simultaneous degenerations of both kinds.

Thus after any further retained prescription on \(B'\), the composite
and the direct prescription land in the same piece and agree as maps.
Contracted branches contribute no sheets. Previously discarded
components retain their prescriptions, since their constant values
avoid the bands of surgery.

For the multiplicities fix \(A_i\to B\) and a final generator
\(D\). Let \(B'_\ell\) range over the components of the separation
of \(B|_F\) retained over \(D\), counting repeated occurrences,
and let \(f_\ell\) be their degrees over \(D\). Write \(p_{\ell q}\)
for the positive degrees of the normalized components of
\(A_i|_F\) over \(B'_\ell\). The specialization count gives
\(\sum_q p_{\ell q}=d_i\) for each \(\ell\). The commutative
square identifies the direct map on each retained component with
the composite. Hence the coefficient of \(D\) in the direct
restriction of this single piece is
\[
  \sum_{\ell,q} p_{\ell q} f_\ell
           =d_i\sum_\ell f_\ell .
\]
Contracted branches and branches over discarded components give
no term on either side. Since each common piece has the same
generator with the same further restrictions, this is equality
in the free abelian group. Iteration proves compatibility along
every flag.

Let \(P_1\) denote the sum of the oriented prism simplices and \(Q\)
the upper end on the chosen finite diagram. With time first the
boundary formula is
\[
 \partial P_1+P_1\partial=Q-\operatorname{id}.
\]
Internal facets cancel with identical prescriptions and opposite orientations,
and the degree count gives the prescribed lateral boundaries.
Every summand of \(Q\) lies in one of the two open sets.
On each open upper simplex choose an index \(j\) with
\(\lambda_j=1\). Use the original height \(H\) on the old parts,
including the two end collars. Assign the constant height
\(r_\ell\) to the inserted segment \(0\leq x\leq L\) at level
\(r_\ell\) and to its limiting halves and centres.
At level \(r_j\) the two halves have been separated. Each half
attaches on only one side of the level, and the other surgery
bands have disjoint height intervals. Hence on each connected
piece the extended height is everywhere at most \(r_j\) or
everywhere at least \(r_j\). Each piece contains a regular
point of strict inequality, on an old collar if it meets a cap,
or off the level otherwise. This also covers the case of an
empty level. The point continues locally in the parameter and
the inequality persists. Thus the choice of side is constant
on the connected open simplex for each indexed piece.
The unchanged labels on the first
side have \(u\leq 2/3\), and those on the second have
\(u\geq1/3\). All changed values lie in a
compact subset of the overlap, by the finite choices and the closed
support margins. The plumbing charts show that the part over
the open simplex is dense in the closed family. The same bounds
therefore hold on the closure. If the original generator already lay
in \(U\) or \(V\), its whole prism lies in the same open set. Hence
any cycle modulo \(E_\bullet(U)+E_\bullet(V)\) bounds modulo that
subcomplex, by the boundary formula. This proves the lemma.
\end{proof}

\subsection{The initial sphere and the cellular argument}\label{subsec:spheres}

The following local calculation also determines the multiplicity
of a surface bundle trace in Section~\ref{sec:surface-traces}.

\begin{lemma}\label{lem:local-trace}
Let \(r>0\), \(k=r+2\), and let
\(f\colon\Delta^r\times S^2\longrightarrow S^k\) be smooth of
relative degree one and constant near the boundary. The based
family \(b\mapsto f_\#([\{b\}]\times[S^2])\) represents
\(\pm[S^k]\) under Almgren's isomorphism.
\end{lemma}

\begin{proof}
Choose an orientation-preserving diffeomorphism
\(\theta\colon\operatorname{int}(I^r)\to\operatorname{int}(\Delta^r)\),
where \(I=[0,1]\). Extend
\(\widetilde f=f\circ(\theta\times\operatorname{id}_{S^2})\)
constantly near the boundary. This is possible since the preimage
under \(\theta\) of a compact subset of the interior is compact.
On a fine dyadic grid write
\(\Lambda(Q)\) for the fillings defining the isomorphism
\cite[Facts~2.6 and~2.8 and the proof of Proposition~3.7]{LimaFilhoCycleMap}.
Use the flat isoperimetric fillings on edges and the mass
isoperimetric fillings in higher dimensions. For a zero boundary
these fillings are zero. Compare them with
\(\Psi(Q)=\widetilde f_\#([Q]\times[S^2])\).
Both chain maps agree on vertices and vanish on the boundary
subcomplex. For an oriented edge \(a=[v_0,v_1]\),
\[
 \mathcal{F}_{S^k}\bigl(\Psi(v_1)-\Psi(v_0)\bigr)
       \leq\mathbf{M}(\Psi(a)).
\]
The right side tends uniformly to zero by the derivative bound.
Fact~2.8 gives small mass for \(\Lambda(a)\), and Fact~2.6 applied
to the signed sums of faces gives small mass on higher cubes.
The derivative bound gives the same conclusion for \(\Psi\)
on every positive-dimensional cube.

Set \(K=0\) on vertices and on the boundary subcomplex. Inductively
the current
\[
             \Lambda(Q)-\Psi(Q)-K(\partial Q)
\]
is a cycle of dimension \(2+\dim Q\) and uniformly small mass,
since the number of faces is bounded. If \(2+\dim Q<k\), fill it
by \(K(Q)\) of uniformly small mass by Fact~2.6. For
\(\dim Q=k-2\) it vanishes by constancy, as its mass is less
than the volume of \(S^k\). After summing over the top cubes,
the interior face terms cancel and the boundary terms are zero.
With compatible orientations we obtain
\[
 \sum_Q\Lambda(Q)=\sum_Q\Psi(Q)
 =\widetilde f_\#([I^r]\times[S^2])
 =f_\#([\Delta^r]\times[S^2])=[S^k].
\]
Reversing the orientation convention changes only the sign.
\end{proof}

\begin{proof}[Proof of Theorem~\ref{thm:trace}]
Write \(\mathsf{E}_r(M)=H_r(E_\bullet(M))\), with \(\mathsf{E}_r=0\) for \(r<0\).
The prism construction of Section~\ref{sec:families} gives homotopy
invariance and vanishing on a point. Every retained incidence is
surjective on each fibre by its positive degree on every target
component. A generator whose image lies in an open set therefore
has all its descendants there. Keeping the same indices under
inclusions, freeness gives
\(E_\bullet(U)\cap E_\bullet(V)=E_\bullet(U\cap V)\).
Lemma~\ref{lem:trace-excision} therefore gives the Mayer--Vietoris
sequence for the indicated covers, natural for maps of covers.
It ends in \(\mathsf{E}_0(M)\longrightarrow0\). The corresponding
shifted homology sequence ends in \(H_2(M,\mathbb{Z})\longrightarrow0\)
because \(H_1(U\cap V,\mathbb{Z})=0\).

Identify \(S^2\) with \(\mathbb{P}^1\). By
Corollary~\ref{cor:relative} the holomorphic complex surjects
on homology through degree \(s\).
Let \(P_a\) be the product over the standard \(a\)-simplex with
fibre \(\mathbb{P}^1\), label the second projection and identity
incidences. For a holomorphic generator \(G\) over \(\Delta^a\)
let \(d(G)\) be the degree of its label on a smooth fibre.
In the constant prism of \(G\), on each upper face of dimension
\(b\) use the label of each nonconstant normalized component as
its covering of \(P_b\) and discard the constant components.
The total degree is locally
constant on each closed specializing family. Indeed the inverse
points of a regular value avoiding all node, critical and contracted
images continue on disjoint disks, and compactness excludes other
points. A family of degree zero stays constant on each connected
fibre. The label on the entire closed family is the required closed
map to the product. Its compositions with earlier incidences agree
because those incidences pull back the label. Take as regular disks
the inverse disks over a small disk about the chosen regular value.
The critical and nodal images supply the additional marks. If the restriction of \(G\)
to a face is \(\sum_j e_j G_j\), the degree formula reads
\(d(G)=\sum_j e_j d(G_j)\), since every discarded component
has degree zero. Hence \(Q(G)=d(G)P_a\) is a chain map.
Using the same upper prescriptions on all faces gives a prism
operator \(P\) with \(\partial P+P\partial=Q-\operatorname{id}\)
in the holomorphic complex. The map \(Q\) fixes the subcomplex
spanned by the \(P_a\). Its differential
in degree \(a>0\) is multiplication by
\(\sum_{i=0}^a(-1)^i\), and \(P_0\) has trace the fundamental class.
Thus the holomorphic homology is zero in positive degrees and
is generated by \(P_0\) in degree zero. The trace of \(P_0\)
shows that its image has infinite order. This proves the
assertion for \(S^2\) through degree \(s\).

For \(k>2\) the two enlarged hemispheres have simply connected
intersection of homotopy type \(S^{k-1}\). For \(0\leq r\leq s\), induction shows that \(\mathsf{E}_r(S^k)\)
is zero except for \(\mathbb{Z}\) at \(r=k-2\). If \(k-2\leq s\),
take \(\Delta^{k-2}\times S^2\) with a smooth label of relative degree
one constant outside an interior ball. A radial diffeomorphism of
the ball onto Euclidean space followed by inverse stereographic
projection gives such a map, using radial growth
\(\exp(1/(1-\rho))\) near the unit boundary. Discard all proper
faces. By Lemma~\ref{lem:local-trace} its trace generates
\(H_k(S^k,\mathbb{Z})\). The trace between the two infinite cyclic
groups is therefore an isomorphism.

For clarity, we may compute on finite polyhedra by taking open
manifold neighbourhoods of linear embeddings and retracting to the
polyhedra. After subdivision the embedded polyhedron is a full
subcomplex, and on its open star normalization of its barycentric
weights gives a retraction. The straight deformation to it preserves
each retraction fibre. Thus inverse images of open subsets and
intersections have the desired homotopy types. Continuous maps and
homotopies of thickenings can be smoothly approximated, relatively
at smooth ends. For the maps of covers below choose slightly wider
target bands than the images of the closed source bands. Approximation
in the fine topology, with a positive pointwise error bound within this margin, gives maps of covers and homotopic restrictions.
This justifies both homotopy invariance and the naturality used below.

A simply connected finite CW complex admits a finite model with one
vertex and no one-cells. Collapse a maximal tree. For each remaining
one-cell attach a disk along the loop and a three-cell along this
disk capped by a nullhomotopy in the old two-skeleton. The new ball
deforms onto its old hemisphere relative to that hemisphere. The union
of the new disks with the one-skeleton is contractible and can now be
collapsed. Use cellular and simplicial approximation and mapping
cylinders for the attaching maps
\cite[Propositions~0.17--0.18 and Theorems~2C.1 and~4.8]{Hatcher}.
The two-skeleton is a wedge of two-spheres, handled by the preceding
calculation and covers with contractible intersection.

Suppose \(B\) is obtained from \(A\) by attaching a \(k\)-cell,
\(k\geq3\), by a map \(a\colon S^{k-1}\longrightarrow A\). Cover the
mapping cone by a neighbourhood of \(A\) and a contractible open
cone with overlap a band about the attaching sphere. For \(k>s+3\) the
inclusion induces isomorphisms through degree \(s\). For \(k=s+3\)
only the cokernel of the attaching map in degree \(s\) is needed,
and naturality identifies it with the corresponding cokernel in
singular homology. Assume \(3\leq k\leq s+2\). Through degree \(s\), the only part
of the exact sequence in which the inclusion may fail to be an
isomorphism is
\[
\begin{aligned}
 0\longrightarrow \mathsf{E}_{k-2}(A)&\longrightarrow \mathsf{E}_{k-2}(B)
 \longrightarrow \mathsf{E}_{k-3}(S^{k-1})\\
 &\xrightarrow{a_*} \mathsf{E}_{k-3}(A)
 \longrightarrow \mathsf{E}_{k-3}(B)\longrightarrow0 .
\end{aligned}
\]
The attaching arrow agrees under trace with the ordinary homology
arrow by naturality. To compare the preceding arrow, collapse \(A\)
to a pole of \(S^k\), mapping the attaching cylinder and cone by
latitude and keeping the sphere coordinate on the overlap. This is
a map of covers of degree one on the overlap up to orientation.
Write \(c\colon B\to S^k\) for the collapse and
\(\partial_{S^k}\) for the connecting isomorphism of the sphere
cover. Identifying the overlaps with \(S^{k-1}\), naturality of
the Mayer--Vietoris sequence and exactness give
\[
 \operatorname{im}\bigl(c_*\colon\mathsf{E}_{k-2}(B)
          \to\mathsf{E}_{k-2}(S^k)\bigr)
       =\partial_{S^k}^{-1}(\ker a_*).
\]
The same calculation applies to singular homology shifted by two.
The two identifications of the infinite cyclic sphere groups
can differ by a sign, which preserves every subgroup. By naturality
of trace for collapse the induced map on these images is an
isomorphism. The short exact sequence with this image as quotient
and the cokernel description in degree \(k-3\) now prove the two
remaining comparisons. Induction over the cells proves the theorem.
\end{proof}

\section{Proof of the main theorem}\label{sec:conclusion}

\begin{proof}[Proof of Theorem~\ref{thm:main}]
For a point both groups vanish. For a smooth integral projective
curve the one-cycle group is discrete, generated by the whole
curve. The generator maps to the fundamental class and both
groups vanish in higher degrees.

Suppose first that \(X\) is rationally connected with \(d\geq2\).
It is simply connected \cite[Proposition~2.3]{KollarFundamental}
and has finite CW type. Let \(r=k-2\) and \(s=r+1\), since a
filling of an \(r\)-cycle uses one additional parameter.
Apply Theorem~\ref{thm:replacement} to \(X\) and \(\mathbb{P}^1\).
In degree \(r\), Corollary~\ref{cor:relative} makes \(i_*\) an
isomorphism and Theorem~\ref{thm:trace} makes \(t_*\) an
isomorphism. The commutative square \eqref{eq:trace-square} gives
\[
 \Phi_{1,k}^X j_*=t_*i_*
\]
with bijective right-hand side. Hence \(j_*\) is injective.
It is surjective by Theorem~\ref{thm:lift}, so we may compose
on the right with its inverse to obtain the desired isomorphism.

For any other \(X\) in the statement with \(d\geq2\),
Proposition~\ref{prop:retract} exhibits both the kernel and the
cokernel as direct summands of the corresponding groups for a
rationally connected \(W\). Those groups vanish by the case just
proved.
\end{proof}

\section{Geometric representatives of homology classes}\label{sec:surface-traces}

We now specify the families that represent certain homology classes.
The construction uses the single family argument of
Section~\ref{subsec:single} and Lemma~\ref{lem:local-trace}.
It is independent of the simultaneous extension on diagrams.

\subsection{Traces of oriented surface bundles}

An oriented surface bundle is a smooth bundle \(p\colon E\longrightarrow B\) with
closed connected oriented real surfaces as fibres and with
orientation-preserving transition maps. When \(B\) is closed and
oriented, we orient \(E\) by the base and the fibres and call
\(s_*[E]\) the trace of a map \(s\colon E\longrightarrow X\).
For a continuous map \(c\colon B\longrightarrow A\) to a topological
abelian group, addition on singular simplices defines a chain map
\(\mathbb{Z}[\operatorname{Sing}_\bullet B]\longrightarrow
\operatorname{Sing}_\bullet A\). By Section~\ref{sec:families}
it induces
\[
 \operatorname{tr}_c\colon H_m(B,\mathbb{Z})\longrightarrow\pi_m(A,0)
 \qquad(m\geq0),
\]
where \(\pi_0(A,0)\) is the group of path components.
No base point for \(c\) is required.

\begin{proposition}\label{prop:surface-lift}
Let \(X\) be a smooth projective rationally connected complex variety.
Let \(p\colon E\longrightarrow B\) be an oriented surface bundle over
a compact smooth manifold, and let \(s\colon E\longrightarrow X\)
be smooth. Give the fibres \(E_b\) smoothly varying compatible complex
structures. There is a continuous map \(c\colon B\longrightarrow
\mathcal{Z}_1(X)\) such that \(\operatorname{cl}\circ c\) is homotopic
in integral flat cycles to \(b\mapsto s_\#[E_b]\). Each value has
the form
\[
 c(b)=(f_b)_*[E_b]-\sum_{i\in I_b}(g_{i,b})_*[\mathbb{P}^1],
\]
where \(f_b\colon E_b\longrightarrow X\) and
\(g_{i,b}\colon\mathbb{P}^1\longrightarrow X\) are holomorphic.
The cardinalities of \(I_b\) and the degrees of the positive and
negative parts are uniformly bounded in a fixed projective embedding.
If \(B\) is closed, connected and oriented of dimension \(m\), then
\[
 \Phi_{1,m+2}^X\bigl(\operatorname{tr}_c([B])\bigr)=\pm s_*[E].
\]
\end{proposition}

\begin{proof}
For a point target take \(c=0\). Otherwise triangulate \(B\) smoothly
and apply Section~\ref{subsec:single} with \(A=\varnothing\) and no
marks, nodes or inherited disks. Here \(s_0=1\), so choosing
\(\epsilon<1/2\) gives \(a=\delta>0\). The principal parts
correct the cokernel on every member of the finite cover.
For each nonzero scale the graph on the replaced disk projects
isomorphically to that disk. At zero scale the separated sphere
cancels the sphere subtracted there. The final main map therefore
has domain \(E_b\), and the disks still active at \(b\) give exactly
the terms indexed by \(I_b\). It is the signed sum that varies
continuously in the flat topology through a collapse.

The positive and negative degrees are bounded separately. There
are only finitely many disks. The maps have uniform derivative
bounds away from the cores, and the necks have area
\(O(\eta^2)\) by the neck estimate in Section~\ref{subsec:single}.
On the remaining parts of the cores the disk and sphere coordinates give compact
families with bounded derivatives. Apply these estimates to a
fixed projective metric. The image of pairs of effective cycles
of bounded degree under subtraction is compact in
\(\mathcal{Z}_1(X)\). Integration is a continuous injection on
this compact set into the Hausdorff group of flat cycles.
Its inverse is continuous on its image. The endpoint thus has
the form \(\operatorname{cl}\circ c\) for a continuous map
\(c\colon B\longrightarrow\mathcal{Z}_1(X)\).

Suppose now that \(B\) is closed, connected and oriented.
For a point base the assertion follows on components from the
flat homotopy. For \(m>0\), in a fixed metric on \(E\) the
fibre currents give a continuous map
\(c_E\colon b\mapsto[E_b]\) to \(\mathcal{Z}^{\mathrm{flat}}_2(E)\),
as one sees by sweeping along short paths in a local trivialization.
We first compute \(\operatorname{tr}_{c_E}([B])\). Under Almgren's
isomorphism its value is \(n[E]\) for some integer \(n\), since
\(E\) is a connected oriented closed manifold of dimension \(m+2\).
In a trivialization over a coordinate ball in \(B\), take a smooth
map \(g\colon E\longrightarrow S^{m+2}\) of degree one, constant outside a ball
contained in the product of that base chart and a fibre disk.
Then \(g_\#c_E\) is zero outside a smaller closed base ball and
factors through the degree-one collapse from \(B\) to \(S^m\).
Regard the latter sphere as \(\Delta^m/\partial\Delta^m\). By
naturality, the image of the fundamental class is represented by
the corresponding single simplex of flat cycles, zero on all faces.
Indeed the quotient simplex is a fundamental cycle in normalized
singular chains. Its constant faces are degenerate for \(m>1\)
and cancel for \(m=1\). Choose its interior parametrization
smooth near the projection of the nonconstant part of \(g\).
Identify the oriented fibre disk with an oriented disk in
\(S^2\) and extend the same map constantly off the disk. This
preserves the degree and the simplex of flat cycles. The calculation in
Lemma~\ref{lem:local-trace} gives \(\pm[S^{m+2}]\). Since
\(g_*[E]=[S^{m+2}]\), naturality gives \(|n|=1\).
The flat homotopy constructed above identifies the trace of
\(\operatorname{cl}\circ c\) with that of \(s_\#c_E\), whose class
is \(n\,s_*[E]\).
\end{proof}

A metric on the oriented vertical tangent bundle supplies the
complex structures by rotation through a positive right angle.
For continuous \(s\) use a smooth approximation homotopic to it
\cite[Chapter~2]{HirschDifferential}. No section of \(p\) is needed.

Let \(\mathcal{Z}_1^{\mathrm{rat}}(X)\) be the subgroup of
\(\mathcal{Z}_1(X)\) generated by irreducible rational curves,
with the subspace topology. Take \(X\) as in
Proposition~\ref{prop:surface-lift} and an oriented \(S^2\)-bundle
over a closed oriented \(m\)-manifold. All the source curves in
the formula for \(c(b)\) are isomorphic to \(\mathbb{P}^1\).
Constant maps contribute zero, and every nonconstant image has
rational normalization by Riemann--Hurwitz. Thus \(c\) is continuous
as a map to this subgroup. Forming \(\operatorname{tr}_c\) there
and using naturality under inclusion, component by component,
shows that every such trace lies in the image of
\begin{equation}\label{eq:rational-trace}
 \pi_{k-2}\bigl(\mathcal{Z}_1^{\mathrm{rat}}(X),0\bigr)
 \longrightarrow L_1H_k(X)
 \xrightarrow{\ \Phi_{1,k}^X\ } H_k(X,\mathbb{Z}),
 \qquad k=m+2 .
\end{equation}
This includes every spherical class, that is, the image of the
fundamental class under a map from \(S^k\). Indeed for \(k>2\)
precompose that map with a degree-one collapse
\(S^{k-2}\times S^2\longrightarrow S^k\). For \(k=2\) take the
base to be a point.

\subsection{A restriction on smooth surface traces}

\begin{proposition}\label{prop:surface-trace-square}
Let \(Y\) be a topological space, let \(p\colon E\longrightarrow B\) be a smooth
bundle of closed connected oriented surfaces over a closed oriented
smooth three-manifold, and let \(s\colon E\longrightarrow Y\) be continuous.
For every \(u\in H^2(Y,\mathbb{Z}/2)\) one has
\[
 \left\langle\operatorname{Sq}^2\operatorname{Sq}^1u,
              \rho_2s_*[E]\right\rangle=0,
\]
where \(\operatorname{Sq}^i\) denotes the \(i\)-th Steenrod square
and \(\rho_2\) denotes reduction modulo two on homology and cohomology.
\end{proposition}

\begin{proof}
Write \(w_i\) for the \(i\)-th Stiefel--Whitney class. Let \(\xi=T_{E/B}\) be the vertical tangent bundle and let \(e=e(\xi)\in H^2(E,\mathbb{Z})\) be its Euler class.
An oriented three-manifold has \(w_2(T_B)=0\) by the Wu formula and
instability of \(\operatorname{Sq}^2\) on \(H^1(B,\mathbb{Z}/2)\)
\cite[Theorem~11.14]{MilnorStasheff}. The tangent
bundle exact sequence and the Whitney formula therefore give
\(w_2(T_E)=\rho_2 e\). Let \(b=s^*u\).
The Wu formula on the oriented five-manifold \(E\), followed by
the Cartan formula, gives
\[
 \begin{split}
 \left\langle\operatorname{Sq}^2\operatorname{Sq}^1b,[E]_2\right\rangle
 &=\left\langle\rho_2e\smile\operatorname{Sq}^1b,[E]_2\right\rangle\\
 &=\left\langle\operatorname{Sq}^1(\rho_2e\smile b),[E]_2\right\rangle
 =0.
 \end{split}
\]
Here \([E]_2=\rho_2[E]\). The second equality uses
\(\operatorname{Sq}^1(\rho_2e)=0\), since \(e\) is integral. The
last equality uses the vanishing of the first Wu class of an
oriented manifold. Naturality gives the assertion.
\end{proof}

Thus a nonzero value of this functional obstructs generation by
traces of smooth oriented surface bundles of arbitrary genus.
The sphere-bundle restriction can already be substantial in degree four.
For example, let
\(Y=\operatorname{Bl}_{\{p_1,p_2\}}\mathbb{P}^2\), with
\(p_1\neq p_2\). Then \(b_2(Y)=3\), whereas an oriented sphere
bundle over a closed oriented connected surface has second Betti
number two. A map of nonzero degree would induce an injection on
second rational cohomology, by Poincar\'e duality, and is therefore
impossible. Thus all such traces in \(H_4(Y,\mathbb{Z})\) vanish,
although \(H_4(Y,\mathbb{Z})\simeq\mathbb{Z}\).
Here \(b_2\) denotes the second Betti number.

Nevertheless \([Y]\) lifts through \eqref{eq:rational-trace}.
Let \(q\colon Y\to Y_1=\operatorname{Bl}_{p_1}\mathbb{P}^2\)
contract the second exceptional curve. The pencil of lines through
\(p_1\) gives a ruling of \(Y_1\). The total transforms of its
fibres form a continuous family of divisors on \(Y\) parametrized
by \(\mathbb{P}^1\), since they belong to the pulled-back pencil.
The only reducible member is the strict transform of the line
through both points plus the second exceptional curve, each with
multiplicity one. All components are rational. Under \(q_*\) this
family becomes the ruling, whose trace is \(\pm[Y_1]\) by the
fibre calculation in the proof of Proposition~\ref{prop:surface-lift}.
Naturality and the degree-one isomorphism on \(H_4\) give the claim.

\subsection{Ample sections and Schubert classes}\label{sec:homogeneous}

We call a continuous map \(r\)-connected if its homotopy fibres
are \((r-1)\)-connected. We use the following form of Lefschetz.
If \(D\) is a smooth ample divisor on a smooth projective
\(n\)-fold \(V\), the inclusion is \((n-1)\)-connected.
Indeed embed \(V\) by a very ample power of the defining line
bundle and take the corresponding power of its section. The
hyperplane thus obtained cuts out \(D\) set theoretically.
By \cite[Theorem~9.1]{FultonLaz} the inverse image \(U\) of a
sufficiently small hyperplane neighbourhood maps to \(V\) by an
\((n-1)\)-connected inclusion. We can arrange
\(D\subset U\subset W\), with \(W\) a tubular neighbourhood of
\(D\) in \(V\). On homotopy groups surjectivity through degree
\(n-1\) follows by factoring through \(W\). For injectivity below
that degree a class from \(D\) killed in \(V\) already dies in
\(U\), hence in \(W\), which retracts to \(D\).

Consequently, for a flag of smooth ample sections
\(Y=X_k\subset X_{k+1}\subset\cdots\subset X_d=X\),
where \(\dim X_j=j\) and \(3\leq k<d\), the inclusion
\(\iota\colon Y\hookrightarrow X\) is \(k\)-connected.
Suppose that \(\operatorname{CH}_0(S)\to\operatorname{CH}_0(Y)\)
is surjective for a closed subset \(S\subseteq Y\) of dimension
at most two. Then
\[
 \Phi_{1,k}^{X}\bigl(\iota_*L_1H_k(Y)\bigr)=H_k(X,\mathbb{Z}).
\]
Indeed relative Hurewicz gives surjectivity on \(H_k\).
Localization gives \(\operatorname{CH}_0(Y\setminus S)=0\).
Since \(\dim Y=k\geq3\), the middle-dimensional comparison on \(Y\)
is an isomorphism by \cite[proof of Proposition~5.6, p.~1977]{VoineaguComparison}.
Proper functoriality gives
the assertion. For example, if
\(-K_X=iH\) with \(H\) ample and globally generated and \(i>d-k\),
general members of \(\lvert H\rvert\) give such a flag by Bertini
and connectedness. Adjunction gives
\(-K_Y=(i-d+k)H|_Y\), so \(Y\) is Fano and hence rationally
connected \cite[Theorem~0.1]{KollarMiyaokaMoriFano}.

\begin{proposition}\label{prop:schubert}
Let \(X\) be a smooth projective complex variety of dimension
\(d\geq3\), and let \(V=G/P\) be a rational homogeneous space
for a connected semisimple complex algebraic group \(G\) and a
parabolic subgroup \(P\). Suppose
\(f\colon X^{\mathrm{an}}\longrightarrow V^{\mathrm{an}}\)
is \(d\)-connected. This holds in particular for the inclusion of
a smooth complete intersection of ample divisors in \(V\).

For \(2\leq k<d\), \(H_k(X,\mathbb{Z})\) vanishes in odd degrees.
In even degrees it has an integral basis given by the fundamental
classes of Bott--Samelson resolutions of Schubert varieties pushed
forward by homotopy lifts along \(f\). If \(X\) is rationally
connected, these basis elements lift through \eqref{eq:rational-trace}.
\end{proposition}

\begin{proof}
For a smooth flag the connectivity assertion follows by successive
applications of Lefschetz as above. Every ample line bundle on
\(G/P\) is very ample \cite[Section~3.1]{BrionKannanBottSamelson}.
To justify the assertion for the given complete intersection, let
\(L_1,\ldots,L_c\) be its defining line bundles. The tuples of
sections whose common zero locus is smooth of the expected dimension
form a nonempty Zariski open subset of
\(\prod_{a=1}^c H^0(V,L_a)\). This open subset is path connected,
and contains tuples giving a smooth flag by Bertini's theorem.
Along a smooth path between the given tuple and such a tuple, the
zero loci form a smooth proper family. Ehresmann's theorem identifies
its fibres, while their inclusions in \(V\) vary by a homotopy.
The connectivity of the inclusion is therefore unchanged.

For any \(d\)-connected \(f\) and \(2\leq k<d\), relative Hurewicz gives
\[
 f_*\colon H_k(X,\mathbb{Z})\longrightarrow H_k(G/P,\mathbb{Z})
\]
as an isomorphism. Filter \(G/P\) by the
dimension of the Schubert cells \cite[\S3.2]{BrionKannanBottSamelson}.
At step \(j\) the relative homology is free on the complex
\(j\)-cells in degree \(2j\) and zero otherwise. The closures of
these cells lift the generators with multiplicity one. The exact
sequences of the filtration give odd homology zero and the integral
Schubert basis in even degrees.

Suppose that \(k=2j\) lies in this range, and let \(W\subset G/P\) be a
\(j\)-dimensional Schubert variety. The Bott--Samelson construction
provides a proper birational morphism \(b\colon Z\longrightarrow W\),
where \(Z\) is smooth and projective and is obtained by successive
\(\mathbb{P}^1\)-bundles. In particular, its last projection
\(Z\longrightarrow Z'\) is a smooth \(\mathbb{P}^1\)-bundle, with
\(Z'\) smooth and projective of dimension \(j-1\). We use this
standard construction of \cite[Section~3]{DemazureSchubert}
and \cite[Section~4.1]{BrionKannanBottSamelson}.

Regard \(b\) as a map to \(G/P\). The real dimension of \(Z\) is
\(2j<d\), so obstruction theory for a fibration replacement of
\(f\) gives a homotopy lift
\(\widetilde{b}\colon Z^{\mathrm{an}}\longrightarrow X^{\mathrm{an}}\)
with \(f\circ\widetilde{b}\) homotopic to \(b\).
For each \(q\)-cell with \(1\leq q\leq2j\), the obstruction to
extending the lift across the cell lies in \(\pi_{q-1}\) of the
homotopy fibre, which vanishes since \(q\leq2j<d\).

With complex orientations \(Z\longrightarrow Z'\) is an oriented
\(S^2\)-bundle. Since \(b\) is birational, \(f_*\widetilde{b}_*[Z]=[W]\).
Thus the lifted classes form an integral basis of \(H_{2j}(X,\mathbb{Z})\).
If \(X\) is rationally connected, the last projection of each
resolution realizes the lift as a sphere-bundle trace, as required.
\end{proof}

For comparison,  Voineagu \cite{VoineaguCylindrical}
treats the Lawson image for generic hypersurfaces of degrees
\(3\) through \(n+1\) in \(\mathbb{P}^{n+1}\).

\subsection{Spherical representatives in degree five}

For a prime \(p\) write \(\mathbb{Z}_{(p)}\) for the localization
of \(\mathbb{Z}\) at \(p\) and \(\mathbb{F}_p=\mathbb{Z}/p\).

\begin{proposition}\label{prop:hurewicz-five}
Let \(T\) be a simply connected finite CW complex and let
\(R=\mathbb{Z}\) or \(R=\mathbb{Z}_{(p)}\).
Assume \(H_2(T,R)\) is free. The following conditions are equivalent.
\begin{enumerate}
\item[\textup{(i)}] \(\pi_3(T)\otimes R=0\).
\item[\textup{(ii)}] \(H_3(T,R)=0\), and the cup product homomorphism
\[
 \mu_R\colon \operatorname{Sym}^2_R H^2(T,R)
          \longrightarrow H^4(T,R)
\]
is injective with a free cokernel.
\end{enumerate}
If \textup{(i)} or equivalently \textup{(ii)} holds, the Hurewicz map
\[
 \pi_5(T)\otimes R\longrightarrow H_5(T,R)
\]
is surjective. For \(R=\mathbb{Z}_{(p)}\) and \(H_3(T,R)=0\),
the condition on \(\mu_R\) is equivalent to injectivity of
\[
 \mu_p\colon \operatorname{Sym}^2_{\mathbb{F}_p}
              H^2(T,\mathbb{F}_p)\longrightarrow H^4(T,\mathbb{F}_p).
\]
\end{proposition}

\begin{proof}
For integral coefficients set \(T_R=T\). For localized coefficients
use the localization \(T_R=T_{(p)}\). By simple connectivity and \cite[Theorem~6.1.2]{MayPonto},
its homotopy groups and its homology with coefficients in \(R\) are
the corresponding localizations of those of \(T\). Let
\(A=H_2(T,R)\). The universal coefficient theorem and Hurewicz give
a map
\[
 u\colon T_R\longrightarrow B=K(A,2)
\]
inducing the identity on \(\pi_2\). If \(A\cong R^\rho\), the space
\(B\) is a product of \(\rho\) copies of
\(\mathbb{CP}^{\infty}\), or its localization, respectively.
Here \(K(A,2)\) denotes an Eilenberg--Mac Lane space. Its \(R\)-homology is free and concentrated in even degrees.
The homotopy exact sequence of \(u\) shows that its homotopy
fibre \(F\) is two-connected with \(\pi_3(F)=\pi_3(T)\otimes R\).
By Hurewicz we have
\(H_3(F,R)=\pi_3(T)\otimes R\). In the Serre spectral sequence
\[
 E^2_{a,b}=H_a(B;H_b(F,R))\Longrightarrow H_{a+b}(T_R,R)
\]
the only possible differential into \(E_{0,3}\) is
\(d_4\colon E^4_{4,0}\longrightarrow E^4_{0,3}\).
Since the base has no odd homology, the edge sequence gives
\[
H_4(T,R)\xrightarrow{u_*}H_4(B,R)
 \longrightarrow \pi_3(T)\otimes R
 \longrightarrow H_3(T,R)\longrightarrow0.
\]
This proves that (i) is equivalent to \(H_3(T,R)=0\) and
surjectivity of \(u_*\) on \(H_4\).

Under \(H_3(T,R)=0\), the universal coefficient theorem identifies
\(H^4(T,R)\) with the \(R\)-dual of \(H_4(T,R)\). The same is true
for \(B\). Both cohomology modules are finite free. Therefore
\(u_*\) factors through \(H_4(T,R)\) modulo torsion, and Smith
normal form shows that it is surjective precisely when its dual
is injective with free cokernel. The polynomial cohomology ring of \(B\) identifies
this dual with \(\mu_R\). If \(x_1,\ldots,x_\rho\) is a basis in
degree two, the degree-four basis consists of
\(x_i^2\) and \(x_ix_j\) for \(i<j\). The mixed monomials have
coefficient one. Thus this argument introduces no factor of two,
including at the prime two.

Now take \(R=\mathbb{Z}_{(p)}\) and suppose \(H_3(T,R)=0\).
Since \(H_2(T,R)\) is free, the universal coefficient theorem gives
\(H^3(T,R)=0\). The coefficient exact sequence consequently
identifies \(H^2(T,\mathbb{F}_p)\) with \(H^2(T,R)\otimes\mathbb{F}_p\)
and injects \(H^4(T,R)\otimes\mathbb{F}_p\) into
\(H^4(T,\mathbb{F}_p)\). A map between finite free modules over
\(\mathbb{Z}_{(p)}\) is an injection with free cokernel if and only
if its reduction modulo \(p\) is injective. This proves the
modulo \(p\) criterion.

Assume now (i). The fibre \(F\) is three-connected.
In total degree five the only possibly nonzero term is
\(E^2_{0,5}=H_5(F,R)\). Indeed \(H_b(F,R)=0\) for
\(1\leq b\leq3\), \(H_1(B;H_4(F,R))=0\), and
\(H_5(B,R)=0\). Consequently the edge map
\(H_5(F,R)\longrightarrow H_5(T_R,R)\) is surjective. Incoming differentials
only take a quotient of \(H_5(F,R)\).

Since \(F\) is three-connected, the Hurewicz map
\(\pi_5(F)\longrightarrow H_5(F,\mathbb{Z})\) is surjective
\cite[\S4.2, Exercise~23]{Hatcher}.
Tensoring with the flat ring \(R\) and using naturality proves the
assertion.
\end{proof}

For the integral application let \(T\) be a simply connected finite
CW complex. Suppose that \(H^3(T,\mathbb{Z})=0\) and \(\mu_{\mathbb{Z}}\)
is injective with free cokernel. The universal coefficient theorem
in degree three shows that \(H_2(T,\mathbb{Z})\) is free and
\(H_3(T,\mathbb{Z})\) is torsion. Since both the source and cokernel
of \(\mu_{\mathbb{Z}}\) are free, \(H^4(T,\mathbb{Z})\) is free.
The universal coefficient theorem in degree four therefore gives
\(\operatorname{Ext}^1(H_3(T,\mathbb{Z}),\mathbb{Z})=0\).
Finite generation implies \(H_3(T,\mathbb{Z})=0\).
Proposition~\ref{prop:hurewicz-five} now gives a spherical
representative for every integral class of degree five. For
\(T=X^{\mathrm{an}}\) with \(X\) rationally connected,
simple connectivity follows from \cite[Proposition~2.3]{KollarFundamental}.
The degree-one collapse used after
Proposition~\ref{prop:surface-lift} then gives representatives
through \eqref{eq:rational-trace} with parameter space \(S^3\).

The image of \eqref{eq:rational-trace} can strictly contain the
spherical classes even on a rational sixfold. Let \(C\subset\mathbb{P}^3\) be a smooth
plane cubic, \(Y=\operatorname{Bl}_C\mathbb{P}^3\) and
\(X=\mathbb{P}^3\times Y\). By the blowup formula
\cite[Theorem~7.31]{VoisinHodge},
\(H^3(Y,\mathbb{Z})\simeq H^1(C,\mathbb{Z})\simeq\mathbb{Z}^2\)
as abelian groups. By the universal coefficient theorem we may
choose \(v\in H^3(Y,\mathbb{Z})\) and
\(\gamma\in H_3(Y,\mathbb{Z})\) with \(\langle v,\gamma\rangle=1\).
Let \(h\) be the hyperplane class and \(\ell\) a line in the first
factor. Then
\[
 \langle \operatorname{pr}_1^*h\smile\operatorname{pr}_2^*v,
             [\ell]\times\gamma\rangle=1.
\]
Every map \(S^5\to X\) pulls both factors of this cup product back
to zero. Hence \([\ell]\times\gamma\) is not spherical.
Since \(Y\) is rational, it is simply connected. By
\cite[\S4.2, Exercise~23]{Hatcher} there exists \(a\colon S^3\to Y\)
with \(a_*[S^3]=\gamma\). The map
\[
 S^3\times\ell\longrightarrow X,\qquad (t,x)\longmapsto(x,a(t))
\]
realizes \([\ell]\times\gamma\) as the trace of a trivial
\(S^2\)-bundle. Thus this class lifts through \eqref{eq:rational-trace}.

\medskip\noindent\textit{Disclosure.}
ChatGPT 6.2 Astra was used for mathematical exploration, literature
searches, drafting, revision and internal checks. The authors take responsibility for the text and the mathematical arguments.

\end{document}